\documentclass[10pt]{amsart}

\usepackage[T1]{fontenc}
\usepackage{lmodern}
\usepackage{graphicx}
\usepackage{microtype}
\usepackage{amsmath}
\usepackage{amssymb}
\usepackage{amsthm}
\usepackage{mathtools}
\usepackage{mathrsfs}
\usepackage{enumitem}
\usepackage[hidelinks]{hyperref}

\hypersetup{
  pdftitle={A Kirby Calculus for Cyclic 3-Orbifolds with Link Singular Set},
  pdfauthor={Juseop Lee},
  pdfsubject={Kirby calculus for cyclic 3-orbifolds},
  pdfkeywords={orbifold, Kirby calculus, framed link, Euler stabilization, surgery trace}
}

\numberwithin{equation}{section}

\newcommand{\C}{\mathbb{C}}
\newcommand{\R}{\mathbb{R}}
\newcommand{\Z}{\mathbb{Z}}
\newcommand{\CP}{\mathbb{CP}}

\newcommand{\Int}{\operatorname{int}}

\newcommand{\orbpartial}{\partial_{\mathrm{orb}}}
\newcommand{\sslash}{\mathbin{/\mkern-6mu/}}

\theoremstyle{plain}
\newtheorem{theorem}{Theorem}[section]
\newtheorem{proposition}[theorem]{Proposition}
\newtheorem{lemma}[theorem]{Lemma}
\newtheorem{corollary}[theorem]{Corollary}

\theoremstyle{definition}
\newtheorem{definition}[theorem]{Definition}

\theoremstyle{remark}
\newtheorem{remark}[theorem]{Remark}

\title[A Kirby Calculus for Cyclic \(3\)-Orbifolds]
{A Kirby Calculus for Cyclic \(3\)-Orbifolds with Link Singular Set}

\author{Juseop Lee}

\subjclass[2020]{57K40, 57R50, 57R70}

\keywords{orbifold, framed link, Kirby calculus, Euler stabilization, surgery trace}

\begin{document}

\begin{abstract}
We establish a Kirby calculus for closed connected oriented cyclic \(3\)-orbifolds whose singular set is a possibly empty link.
Every such orbifold admits a surgery presentation by an integral framed link in \(S^3\) with a positive integer label on each component.
The orbifold Kirby moves are label-preserving framed isotopies, split smooth \(\pm1\)-stabilizations, \textit{Euler stabilizations}, and handle slides over components labeled by \(1\).
Two diagrams are related by a finite sequence of these moves and their inverses if and only if the orbifolds they represent are orientation-preservingly orbifold diffeomorphic.
Euler stabilization cannot be omitted from the calculus.
The calculus also classifies pairs consisting of a closed connected oriented smooth \(3\)-manifold and an unoriented link with prescribed component labels up to orientation- and label-preserving diffeomorphism.
As an application, we construct a knot with the same smooth zero-trace as \(13n_{65}\).
Using the associated dualizable pattern, we prove that \(13n_{65}\) has infinite order in the smooth knot concordance group.
\end{abstract}

\maketitle

\setcounter{tocdepth}{2}
\tableofcontents

\section{Introduction}

Kirby's theorem gives a complete set of moves for surgery presentations of closed oriented \(3\)-manifolds by framed links in \(S^3\) \cite{kirby1978calculus}.
The surgery trace is obtained from \(S^3\times[0,1]\) by attaching \(2\)-handles along the framed link in \(S^3\times\{1\}\).
The boundaries of the cocore disks are the surgery-dual knots in the surgered manifold.
We distinguish some of these knots.
A normal push-off of each corresponding cocore disk determines a longitude on the boundary of a tubular neighborhood of the knot.
An orientation-preserving diffeomorphism of the resulting pairs need not preserve these longitudes.
With compatible orientations, the image of a longitude may differ from the corresponding longitude by an integral multiple of the meridian.

Turaev's generalized Kirby moves give a calculus for surgery presentations with a colored ribbon graph disjoint from the surgery link \cite[Chapter~II, Section~3.1, pp.~86--87]{turaev2010quantum}.
A surgery-dual knot can be represented by a meridian of the corresponding surgery component, but the generalized Kirby moves need not preserve this form of the presentation.
We seek a complete calculus for such pairs in which the distinguished knots are surgery-dual knots at every stage.
We also require that the effect of each move on the longitudes determined by the corresponding cocore disks be explicit.

We equip the surgery trace with an orbifold structure having nontrivial cyclic isotropy along the distinguished cocore disks and trivial isotropy elsewhere.
The singular set of the outgoing boundary then consists of the distinguished surgery-dual knots.
We establish a Kirby calculus for closed connected oriented cyclic \(3\)-orbifolds whose singular set is a possibly empty link.
The calculus includes a move called \textit{Euler stabilization}.
We use this move to reduce the comparison of two orbifold surgery presentations to that of framed links in a fixed \(3\)-manifold with boundary.
We then apply Habiro and Widmer's extension of the Fenn--Rourke theorem to \(3\)-manifolds with boundary \cite[Theorem~2.2]{habirowidmer2014kirby} to prove completeness.

A \textit{labeled framed link} \(D\) is a finite link in \(S^3\) with an integer framing and a positive integer label on each component.
The components are unoriented and unordered.
We write \(M\sslash G\) for the quotient orbifold of \(M\) by a finite group \(G\) acting smoothly and effectively.
We write \(|\mathcal{O}|\) for the underlying space of an orbifold \(\mathcal{O}\).
We denote its singular set by \(\Sigma(\mathcal{O})\).

A component labeled by \(1\) represents a smooth \(2\)-handle.
For \(q\geq2\), let \(C_q\) be the cyclic group generated by \(\zeta_q=e^{2\pi i/q}\).
A component labeled by \(q>1\) represents the cyclic orbifold \(2\)-handle
\[
\mathcal{H}_q=(D_z^2\times D_w^2)\sslash C_q,
\qquad
\zeta_q\cdot(z,w)=(\zeta_qz,w).
\]
The attaching region of \(\mathcal{H}_q\) is a smooth solid torus.
Its singular set is the cocore disk \(\{0\}\times D_w^2\).
Attaching these handles to \(S^3\times[0,1]\) along the components of \(D\) in \(S^3\times\{1\}\) with their prescribed framings gives an \textit{orbifold trace} \(\mathcal{X}(D)\).
Let \(\mathcal{O}(D)\) be its outgoing boundary.
The label of each component equals the isotropy order along its surgery-dual knot in \(\mathcal{O}(D)\).
We specify the handle attachments in Definition~\ref{def:labeled-diagram}.

\begin{proposition}[Surgery presentation]\label{prop:presentation-existence}
Let \(\mathcal{O}\) be a closed connected oriented cyclic \(3\)-orbifold whose singular set is a possibly empty link.
There is a labeled framed link \(D\) such that \(\mathcal{O}\) and \(\mathcal{O}(D)\) are orientation-preservingly orbifold diffeomorphic.
\end{proposition}

We call the following operations \textit{orbifold Kirby moves}.
\begin{enumerate}[label=\textnormal{(O\arabic*)}]
\item A \textit{label-preserving framed isotopy}.
\item A \textit{split smooth \(\pm1\)-stabilization}.
\item A \textit{Euler stabilization}.
\item A \textit{handle slide over a component labeled by \(1\)}.
\end{enumerate}
In \textnormal{(O2)}, the added component has label \(1\).
In \textnormal{(O4)}, the sliding component retains its label.
The usual isotopy realizing a slide over a component with nontrivial label crosses the singular core of its belt region.

Let \((K;n,q)\) denote a component \(K\) with framing \(n\) and label \(q>1\).
For \(\varepsilon\in\{-1,1\}\), an Euler stabilization of sign \(\varepsilon\) and its inverse are given by the local replacement
\begin{equation}
(K;n,q)
\longleftrightarrow
(K;n+\varepsilon,1)\cup(\mu_K;\varepsilon,q),
\label{eq:intro-euler}
\end{equation}
where \(\mu_K\) is a meridian of \(K\).
Euler stabilization transfers the nontrivial label from \(K\) to \(\mu_K\).
Since \(K\) now has label \(1\), handle slides over \(K\) are allowed.
See Definition~\ref{def:euler-stabilization} for the precise definition.
Two diagrams are equivalent if they are related by a finite sequence of orbifold Kirby moves and their inverses (Definition~\ref{def:diagram-equivalence}).

Theorem~\ref{thm:diagram-completeness} is our first main result.

\begin{theorem}[Orbifold Kirby calculus]\label{thm:diagram-completeness}
Let \(D_0\) and \(D_1\) be labeled framed links.
The following conditions are equivalent.
\begin{enumerate}[label=\textnormal{(\roman*)}]
\item There is an orientation-preserving orbifold diffeomorphism from \(\mathcal{O}(D_0)\) to \(\mathcal{O}(D_1)\).
\item The diagrams \(D_0\) and \(D_1\) are related by a finite sequence of orbifold Kirby moves and their inverses.
\end{enumerate}
\end{theorem}

Fix a set \(Q\subseteq\{2,3,\ldots\}\).
A \textit{\(Q\)-labeled pair} \((M,L)\) consists of a closed connected oriented smooth \(3\)-manifold \(M\) and a possibly empty smooth unoriented link \(L\subset M\) with a label in \(Q\) on each component.
A diffeomorphism of such pairs is \textit{label-preserving} if it preserves the label of each link component.

\begin{corollary}\label{cor:labeled-pairs}
For a diagram \(D\) with labels in \(\{1\}\cup Q\), label each component of the singular link of \(\mathcal{O}(D)\) by its isotropy order.
The assignment
\[
D\longmapsto \bigl(|\mathcal{O}(D)|,\Sigma(\mathcal{O}(D))\bigr)
\]
induces a bijection between the equivalence classes of these diagrams and the orientation- and label-preserving diffeomorphism classes of \(Q\)-labeled pairs.
\end{corollary}

Taking \(Q=\{3\}\) gives a calculus for pairs \((M,L)\) with unordered link components.
For a link with \(r\) components, assigning the labels \(2,\ldots,r+1\) in the prescribed order gives a calculus for pairs with ordered link components.
To distinguish only selected components, assign distinct labels to these components and a common label different from them to the remaining components.
A label-preserving diffeomorphism may then permute only the remaining components.
By Corollary~\ref{cor:labeled-pairs}, a function on labeled framed links with labels in \(\{1\}\cup Q\) defines an invariant of \(Q\)-labeled pairs if and only if it is invariant under \textnormal{(O1)}--\textnormal{(O4)}.

A sequence of orbifold Kirby moves and their inverses induces an orientation-preserving diffeomorphism between the exteriors of the singular links.
Choose orientations of the corresponding singular circles so that the induced diffeomorphism preserves their orientations.
The diffeomorphism sends each meridian to the corresponding meridian.
The signs and directions of the Euler stabilizations on the corresponding components determine the images of the longitudes associated with the cocore disks (Proposition~\ref{prop:euler-slope}).
Since the meridian and the longitude determined by the cocore disk form a basis of the first homology of each peripheral torus, we obtain the image of every filling slope.
Dehn fillings of the two exteriors along corresponding slopes give orientation-preservingly diffeomorphic \(3\)-manifolds.

A diffeomorphism between zero surgeries has property \(U\) if the image of the zero-framed meridian of the first knot can be represented by a zero-framed unknot in the standard surgery diagram of the second knot.
Manolescu and Piccirillo show that any diffeomorphism with property \(U\) extends over the smooth zero-traces \cite[Definition~3.12 and Theorem~3.13]{manolescupiccirillo2023zero}.

Manolescu listed \(13n_{65}\) as an example of a knot whose smooth sliceness was unknown \cite[Figure~18(a)]{manolescu2026knots}.
Grlj proved that this knot is not smoothly slice by combining Sano's operator on Khovanov homology with the Steenrod square \(\mathrm{Sq}^{2}\) \cite[Corollary~4.7(ii)]{grlj2026khovanov}.
We give an independent proof using the orbifold Kirby calculus.

\begin{theorem}\label{thm:13n65-genus}
There is a knot \(J_{48}\) with the same smooth zero-trace as \(13n_{65}\) and \(s_{\mathbb F_3}(J_{48})=2\).
In particular, \(13n_{65}\) is not smoothly slice.
\end{theorem}

The inverse of the sequence of moves in Section~\ref{sec:application} gives an orientation-preserving diffeomorphism from zero surgery on a knot \(J_{48}\) to zero surgery on \(13n_{65}\).
Since each diagram has a unique component with a nontrivial label, the diffeomorphism carries the surgery-dual knot of \(J_{48}\) to a knot represented by an unknot in the standard surgery diagram of \(13n_{65}\).
The first and last moves in the inverse sequence are a positive Euler stabilization and the inverse of a positive Euler stabilization, respectively.
All other moves preserve the longitudes determined by the singular cocore disks.
The changes of longitude under the first and last moves cancel.
Thus the image of the zero-framed meridian of \(J_{48}\) is represented by a zero-framed unknot in the standard surgery diagram of \(13n_{65}\).
The diffeomorphism therefore has property \(U\) and extends over the smooth zero-traces.
By the trace embedding lemma \cite[Lemma~3.5]{manolescupiccirillo2023zero}, \(13n_{65}\) is smoothly slice if and only if \(J_{48}\) is smoothly slice.
Since \(s_{\mathbb F_3}(J_{48})=2\), the Rasmussen genus bound implies that neither knot is smoothly slice.
JungHwan Park pointed out that \(13n_{65}\), regarded as a knot in the exterior of this unknot, defines a dualizable pattern.
He suggested applying a result of Donatone, Kegel, Lewark, and Tru\"ol \cite[Proposition~15]{donatone2026conway}.
Using the dual of this pattern, we prove that \(13n_{65}\) has infinite order in the smooth knot concordance group (Corollary~\ref{cor:13n65-infinite-order}).

Label-preserving framed isotopies and handle slides over components labeled by \(1\) induce orbifold diffeomorphisms of the traces carrying the corresponding singular cocore disks to one another.
A split smooth stabilization is realized by taking the connected sum of the trace with \(\CP^2\) or \(\overline{\CP}^{\,2}\) away from these disks.

Euler stabilization arose from the question of how to stabilize a closed \(4\)-orbifold so that it bounds a \(5\)-orbifold.
Let \(\Delta_K\) be the singular cocore disk corresponding to \((K;n,q)\).
Orient \(\CP^2\) so that a projective line has self-intersection \(\varepsilon\), and equip it with a cyclic orbifold structure having isotropy order \(q\) along the line and trivial isotropy elsewhere.
Euler stabilization of sign \(\varepsilon\) is realized by taking the orbifold connected sum of the trace with this orbifold at an interior point of \(\Delta_K\) and a point of the projective line.
Under the orbifold diffeomorphism in Proposition~\ref{prop:euler-realization}, the cocore disk of the handle attached along \(\mu_K\) corresponds to the connected sum of \(\Delta_K\) with the projective line.
For corresponding boundary framings, the relative Euler number of the normal bundle of the new disk in the underlying smooth manifold equals that of the original disk plus \(\varepsilon\) (Proposition~\ref{prop:euler-slope}).

After forgetting the labels, the replacement in \eqref{eq:intro-euler} is realized by a split smooth stabilization and a handle slide, up to framed isotopy.
However, Euler stabilization cannot be omitted from the orbifold Kirby calculus.
Proposition~\ref{prop:euler-necessary} gives labeled diagrams with orientation-preservingly orbifold diffeomorphic outgoing boundaries that cannot be related by \textnormal{(O1)}, \textnormal{(O2)}, and \textnormal{(O4)} and their inverses.

For two diagrams related by an Euler stabilization, represent the distinguished surgery-dual knots by meridians of the corresponding surgery components and color them by the isotropy orders of the knots.
Choose the orientations and framings of the meridians so that they correspond under the induced diffeomorphism of pairs.
Turaev's theorem then gives a sequence of generalized Kirby moves relating the two presentations \cite[Chapter~II, Section~3.1, pp.~86--87]{turaev2010quantum}.

To apply Habiro and Widmer's theorem, we reduce the comparison of two orbifold surgery diagrams to that of framed links in a fixed \(3\)-manifold with boundary.
Let \(f\colon\mathcal{O}(D_0)\to\mathcal{O}(D_1)\) be an orientation-preserving orbifold diffeomorphism, and suppose that the singular links are nonempty.
The images of the boundary circles under \(f\) determine a correspondence between the singular cocore disks of the two traces.
Choose orientations of the corresponding boundary circles so that \(f\) preserves their orientations.
Under the peripheral homomorphism induced by \(f\), the image of the longitude determined by each disk differs from the longitude determined by the corresponding disk by an integral multiple of the meridian.
By Proposition~\ref{prop:euler-slope}, Euler stabilization changes this difference by \(1\) or \(-1\) and leaves the differences for the other disks unchanged.
Thus we can make all these differences zero by Euler stabilizations of appropriate signs.

We then apply a positive Euler stabilization to each component with a nontrivial label in both diagrams.
The components with nontrivial labels now form a \(+1\)-framed unlink in each diagram, and the agreement of the longitudes is preserved.
Removing tubular neighborhoods of the singular circles gives manifolds obtained by ordinary surgery in the exteriors of these unlinks.
We identify the two unlink exteriors by an ambient isotopy carrying the corresponding oriented components to one another.
Since the induced diffeomorphism between the surgered exteriors preserves the meridians and the longitudes determined by the cocore disks, its restriction to each boundary torus induces the identity on first homology under this identification.
By an isotopy on collars of the boundary tori, we obtain a diffeomorphism relative to the boundary.

In each diagram, the unlink components bound pairwise disjoint disks.
Each disk intersects a distinct component labeled by \(1\) transversely in exactly one point and is disjoint from the remaining surgery components.
The homotopy classes of these components normally generate the fundamental group of the unlink exterior.
Thus both surgery traces in the unlink exterior are simply connected.
The fundamental group and homology conditions in Habiro and Widmer's theorem are therefore satisfied.
Their theorem gives a finite sequence of split \(\pm1\)-stabilizations, handle slides, framed isotopies, and their inverses in the interior of the unlink exterior.
Since all surgery components in the exterior have label \(1\), these moves are orbifold Kirby moves when the labeled unlink is kept fixed.
We then reverse the Euler stabilizations on the second diagram to recover \(D_1\).

The singular set of a closed oriented \(3\)-orbifold may have trivalent vertices.
The orders of the edges incident to a \textit{dihedral vertex} are \((2,2,q)\) for \(q\geq2\).
The orders of the edges incident to a \textit{polyhedral vertex} are \((2,3,3)\), \((2,3,4)\), or \((2,3,5)\) \cite[Definition~2.1 and Proposition~2.2]{choi-lee-handles-II}.
In \cite[Theorem~4.6 and Lemma~4.7]{choi-lee-handles-II}, we construct closed oriented \(3\)-orbifolds by attaching orbifold handles successively starting from \(S^3\).
The attaching region of a handle that creates vertices contains singular points in the belt regions of previously attached handles.
Since orbifold attaching embeddings preserve local groups, such an attaching region cannot be embedded in the initial smooth \(S^3\).
Thus, in the presence of vertices, the successive handle attachments cannot be represented by a single labeled framed link of the form used here.

The index-\(2\) surgery described in \cite[Lemma~4.4]{choi-lee-handles-II} removes two distinct vertices of type \((2,2,q)\) joined by an edge of order \(q\).
It replaces a neighborhood of the edge and its endpoints by a ball whose singular set consists of two properly embedded arcs of order \(2\).
The diffeomorphism type of the outgoing orbifold may depend on the choice of edge.
For example, consider a \(3\)-orbifold with underlying space \(S^3\) whose singular set consists of a theta graph and the \(1\)-skeleton of a tetrahedron embedded in disjoint balls.
All edges have order \(2\).
After surgery along an edge of the theta graph, the singular set has a circle component.
After surgery along an edge of the tetrahedron, every component of the singular set contains a vertex.

In the cyclic charts along an oriented surface, the quotient map on normal disks is \(z\mapsto z^q\), as in Kronheimer and Mrowka \cite[Section~2(i) and Section~8(ii)]{kronheimermrowka1995surfaces}.
The handle \(\mathcal{H}_q\) is the index-\(2\) handle in Family \(1'\) of \cite[Section~3.3 and Proposition~4.3]{choi-lee-handles-I} with \(m=n=s=1\) and \(r'=q\).
The coordinate plane on which \(C_q\) acts by rotations is the negative eigenspace.
The handle \(\mathcal{H}_q\) is obtained by interchanging the two disk factors of the \(\rho_{1',q}\)-handle used in \cite[Lemma~4.5]{choi-lee-handles-II}.

\begin{remark}\label{rem:pair-diffeomorphism-versus-link-isotopy}
Markov theorems formulated with mixed braids classify oriented links in a fixed closed connected oriented \(3\)-manifold up to ambient isotopy.
Lambropoulou and Rourke fix a surgery braid for the ambient manifold.
Their moves are \(L\)-moves and braid band moves \cite[Theorem~5.10]{lambropoulourourke1997markov}.
Ambient isotopy in a fixed manifold is finer than orientation-preserving diffeomorphism of pairs.
For \(Q=\{3\}\), Corollary~\ref{cor:labeled-pairs} classifies unoriented links in \(M\) up to orientation-preserving self-diffeomorphisms of \(M\).
Such self-diffeomorphisms need not be isotopic to the identity.
\end{remark}

Section~\ref{sec:cyclic-diagrams} defines the diagrams and proves Proposition~\ref{prop:presentation-existence}.
Section~\ref{sec:euler-stabilization} constructs Euler stabilization and computes its effect on the relative normal Euler number.
Section~\ref{sec:soundness} proves that the orbifold Kirby moves preserve the outgoing orbifold.
Section~\ref{sec:unlink-exterior} uses Euler stabilization to obtain diagrams in which the components with labels greater than \(1\) form an unlink.
We then compare the framed links in the exterior of the unlink.
Section~\ref{sec:completeness} proves Theorem~\ref{thm:diagram-completeness} and Corollary~\ref{cor:labeled-pairs}.
Section~\ref{sec:euler-necessity} proves the necessity of Euler stabilization.
Section~\ref{sec:application} proves Theorem~\ref{thm:13n65-genus} and Corollary~\ref{cor:13n65-infinite-order}.

\section*{Acknowledgments}

The author thanks Suhyoung Choi for guidance and many helpful discussions throughout this work.
The author also thanks JungHwan Park for pointing out the dualizable pattern associated with the surgery diagram in Section~\ref{sec:application} and for suggesting the application of Proposition~15 in \cite{donatone2026conway}.
The author is grateful to Jaewon Lee for many helpful discussions on the topology of \(4\)-manifolds.

\section{Labeled framed links and cyclic orbifold handles}
\label{sec:cyclic-diagrams}

In this section, we define labeled framed links and their orbifold traces.
We prove Proposition~\ref{prop:presentation-existence} and define split smooth stabilization.

We use effective smooth orbifolds.
For a quotient orbifold \(M\sslash G\), we have \(|M\sslash G|=M/G\).
We denote the orbifold boundary of \(\mathcal{O}\) by \(\orbpartial\mathcal{O}\).

Throughout this paper, we assume that the orbifolds are compact and oriented.
If the fixed subspace of the local tangent representation has codimension two, the local group acts by rotations on the oriented normal plane.
Diffeomorphisms preserve orientation unless otherwise specified.

We refer to \cite{choi-lee-handles-I} for the definition and classification of orbifold handles.

\begin{definition}\label{def:cyclic-handle}
For \(q\geq2\), define
\[
\mathcal{H}_q=(D_z^2\times D_w^2)\sslash C_q,
\qquad
\zeta_q\cdot(z,w)=(\zeta_q z,w).
\]
Equip \(\mathcal{H}_q\) with the function induced by \(F_q(z,w)=-|z|^2+|w|^2\).
For \(q=1\), let \(\mathcal{H}_1=D_z^2\times D_w^2\) with the same function.
We call \(\mathcal{H}_q\) the \textit{cyclic orbifold \(2\)-handle of order \(q\)}.
\end{definition}

The critical point has Morse index \(2\).
Let \(C_1\) be the trivial group.
The attaching and belt regions are
\[
\mathcal{A}_q=(S_z^1\times D_w^2)\sslash C_q
\qquad\text{and}\qquad
\mathcal{B}_q=(D_z^2\times S_w^1)\sslash C_q.
\]
The action of \(C_q\) on \(S_z^1\) is free.
Thus \(\mathcal{A}_q\) is a smooth solid torus.
The belt region is \(\mathcal{B}_q=(D_z^2\sslash C_q)\times S_w^1\).
For \(q>1\), its core circle has isotropy order \(q\).
For \(q>1\), a point represented by \((z,w)\) in \(\mathcal{H}_q\) has nontrivial isotropy group precisely when \(z=0\).
Thus the singular set of \(\mathcal{H}_q\) is the cocore disk \(\Delta_q=\{0\}\times D_w^2\).

\begin{definition}\label{def:labeled-diagram}
A \textit{labeled framed link} \(D\) is a finite collection of framed knots in \(S^3\).
Write \(D=\{(K_i;n_i,q_i)\}_{i=1}^m\).
Here \(n_i\in\Z\) is the framing and \(q_i\in\Z_{>0}\) is the label.
The components are disjoint, unoriented, and unordered.
The \textit{orbifold trace} \(\mathcal{X}(D)\) is obtained from \(S^3\times[0,1]\) by attaching \(\mathcal{H}_{q_i}\) along \(K_i\subset S^3\times\{1\}\) with framing \(n_i\) for each \(i\).
Its incoming boundary is \(S^3\times\{0\}\).
Its outgoing boundary is denoted by \(\mathcal{O}(D)\).
\end{definition}

For every trace considered below, \(\partial_-\) and \(\partial_+\) denote the incoming and outgoing boundaries, respectively.
Thus \(\partial_-\mathcal{X}(D)=S^3\) and \(\partial_+\mathcal{X}(D)=\mathcal{O}(D)\).

The quotient coordinate
\begin{equation}
u=z^q
\label{eq:quotient-normal-coordinate}
\end{equation}
identifies \(|\mathcal{H}_q|\) with \(D_u^2\times D_w^2\).
We use this coordinate to equip the underlying space with a smooth structure.
This smooth structure agrees with the usual smooth structure on the attaching solid torus.
Consequently, \(|\mathcal{X}(D)|\) is the ordinary smooth \(2\)-handle trace of the underlying framed link.

Let \(\Delta_i\) be the cocore disk of the handle attached along \(K_i\).
The attaching regions are smooth and disjoint.
Consequently,
\[
\Sigma(\mathcal{X}(D))=\bigsqcup_{q_i>1}\Delta_i,
\qquad
\Sigma(\mathcal{O}(D))=\bigsqcup_{q_i>1}\partial\Delta_i.
\]
The circle \(\partial\Delta_i\) is the \textit{surgery-dual knot} associated with \(K_i\).
It is the core of the solid torus attached along \(K_i\).
Its isotropy order is \(q_i\).

\begin{proof}[Proof of Proposition~\ref{prop:presentation-existence}]
Write \(\Sigma(\mathcal{O})=\gamma_1\sqcup\cdots\sqcup\gamma_r\).
Let \(q_i\) be the isotropy order of \(\gamma_i\).
If \(r=0\), the conclusion follows from the Lickorish-Wallace surgery presentation theorem \cite{lickorish1962representation,wallace1960modifications} by assigning label \(1\) to every surgery component.
Assume \(r>0\).

Orient each circle \(\gamma_i\).
Choose pairwise disjoint closed tubular neighborhoods \(\nu(\gamma_i)\) using an invariant metric on \(\mathcal{O}\).
The structure group of the oriented disk fibers is \(\mathrm{SO}(2)/C_{q_i}\).
Since this group is connected and \(\gamma_i\) is a circle, we have
\[
\nu(\gamma_i)\cong\mathcal{B}_{q_i}
=(D_z^2\sslash C_{q_i})\times S_w^1.
\]
The orbifold \(\mathcal{B}_{q_i}\) is the belt region of \(\mathcal{H}_{q_i}\).
The attaching region \(\mathcal{A}_{q_i}=(S_z^1/C_{q_i})\times D_w^2\) of \(\mathcal{H}_{q_i}\) is a smooth solid torus.

For each \(i\), attach the reversed cyclic handle \(\mathcal{H}_{q_i}\) to \(\mathcal{O}\) by identifying its belt region \(\mathcal{B}_{q_i}\) with \(\nu(\gamma_i)\).
This replaces each singular solid torus \(\nu(\gamma_i)\) by the smooth solid torus \(\mathcal{A}_{q_i}\).
The resulting orbifold cobordism is from \(\mathcal{O}\) to a closed connected oriented smooth \(3\)-manifold \(M\).
Let \(J_i\subset M\) be the core of the solid torus \(\mathcal{A}_{q_i}\).
The product structure of \(\mathcal{A}_{q_i}\) determines a framing of \(J_i\).
Reversing this cobordism gives an orbifold cobordism from \(M\) to \(\mathcal{O}\) obtained by attaching the cyclic handles \(\mathcal{H}_{q_i}\) along the framed knots \(J_i\).

By the Lickorish-Wallace surgery presentation theorem \cite{lickorish1962representation,wallace1960modifications}, choose an integral framed link \(L\subset S^3\) whose surgery is \(M\).
Let \(L^*\subset M\) be the surgery-dual link of \(L\).
The smooth surgery trace of \(L\) is a cobordism from \(S^3\) to \(M\).
Attach the cyclic handles \(\mathcal{H}_{q_i}\) along the framed knots \(J_i\subset M\).
This gives an orbifold cobordism from \(S^3\) to \(\mathcal{O}\).

After a framed isotopy in \(M\), choose the attaching solid tori of the \(J_i\) disjoint from \(L^*\).
Choose a closed tubular neighborhood \(N(L^*)\) disjoint from these attaching regions.
The surgery on \(L\) gives an orientation-preserving diffeomorphism
\begin{equation}
S^3\setminus\Int N(L)
\longrightarrow
M\setminus\Int N(L^*).
\label{eq:presentation-exterior-diffeomorphism}
\end{equation}
Pull back the attaching solid tori by this diffeomorphism.
Denote their core knots by \(\widetilde J_i\subset S^3\setminus N(L)\).
Each \(\widetilde J_i\) inherits an integral framing.

Since the attaching regions are pairwise disjoint, all handles can be attached along the framed link \(L\sqcup\widetilde J_1\sqcup\cdots\sqcup\widetilde J_r\) in \(S^3\) without changing the orbifold diffeomorphism type of the cobordism.

Set \(D=L\sqcup\widetilde J_1\sqcup\cdots\sqcup\widetilde J_r\).
Assign label \(1\) to every component of \(L\) and label \(q_i\) to \(\widetilde J_i\).
There is an orientation-preserving orbifold diffeomorphism from \(\mathcal{O}(D)\) to \(\mathcal{O}\).
\end{proof}

For \(\varepsilon\in\{-1,1\}\), put
\[
\CP^2_\varepsilon=
\begin{cases}
\CP^2,&\varepsilon=1,\\
\overline{\CP}^{\,2},&\varepsilon=-1.
\end{cases}
\]

\begin{definition}\label{def:kirby-stabilization}
Let \(B\subset S^3\setminus D\) be a \(3\)-ball.
Adding an \(\varepsilon\)-framed unknot \(U\subset\Int B\) with label \(1\) is called a \textit{split smooth \(\varepsilon\)-stabilization}.
Let \(h_U^2\) be the smooth \(2\)-handle attached along \(U\times\{1\}\) with framing \(\varepsilon\).
We fix a diffeomorphism
\begin{equation}
\bigl(B\times[0,1]\bigr)\cup h_U^2
\longrightarrow
\bigl(B\times[0,1]\bigr)\#\CP^2_\varepsilon.
\label{eq:kirby-stabilization-trace}
\end{equation}
The connected sum is taken in the interior.
The diffeomorphism is the identity on collars of \(B\times\{0\}\) and \(\partial B\times[0,1]\).
Its restriction to the outgoing boundary gives the identification used for this move.
\end{definition}

This is Kirby's operation one with prescribed sign \cite[p.~35]{kirby1978calculus}.
The existence of the diffeomorphism in \eqref{eq:kirby-stabilization-trace} follows from the standard handle decomposition of punctured \(\CP^2_\varepsilon\) with one \(0\)-handle and one \(2\)-handle.
Extending this diffeomorphism by the identity gives an orbifold diffeomorphism
\[
\mathcal{X}(D\cup U)\longrightarrow
\mathcal{X}(D)\#\CP^2_\varepsilon.
\]
This diffeomorphism is the identity on the incoming boundary and on neighborhoods of all singular cocore disks.

\section{Euler stabilization}
\label{sec:euler-stabilization}

In this section, we define Euler stabilization and realize it by an orbifold connected sum.
We compute its effect on the relative normal Euler number and the peripheral slopes.

\subsection{The cyclic orbifold along a projective line}

Let \(\ell_\varepsilon\subset\CP^2_\varepsilon\) be a projective line with \(\ell_\varepsilon\cdot\ell_\varepsilon=\varepsilon\).

\begin{definition}\label{def:projective-orbifold}
For \(q\geq2\), let \(\mathcal{P}_{\varepsilon,q}\) be the oriented cyclic \(4\)-orbifold whose underlying space is \(\CP^2_\varepsilon\) and whose singular set is \(\ell_\varepsilon\) with isotropy order \(q\).
The local group \(C_q\) acts by rotations on the oriented normal plane of \(\ell_\varepsilon\).
\end{definition}

The orbifold structure of \(\mathcal{P}_{\varepsilon,q}\) is obtained by the construction of Kronheimer and Mrowka \cite[Section~2(i) and Section~8(ii)]{kronheimermrowka1995surfaces}.
In local charts along \(\ell_\varepsilon\), the normal coordinate \(u\) on the underlying space is given by \(u=z^q\).
The orbifold diffeomorphism type of \(\mathcal{P}_{\varepsilon,q}\) is independent of the choice of tubular neighborhood of \(\ell_\varepsilon\) \cite[Section~2(i)]{kronheimermrowka1995surfaces}. 

Let \(p\) be an interior point of an oriented singular surface with constant isotropy order \(q\).
Choose an oriented cyclic chart centered at \(p\), with coordinates
\[
(z,w)\in\C_z\times\C_w,
\qquad
\zeta_q\cdot(z,w)=(\zeta_q z,w).
\]
For sufficiently small \(r>0\), define
\[
\widetilde B_{q,r}
=
\left\{(z,w)\in\C^2\mid |z|^{2q}+|w|^2\leq r^2\right\}.
\]
This is a smooth \(C_q\)-invariant \(4\)-ball.
In the quotient coordinate \(u=z^q\), its image is the standard smooth ball
\[
B_r^4
=
\left\{(u,w)\in\C^2\mid |u|^2+|w|^2\leq r^2\right\}.
\]
The disk \(\widetilde B_{q,r}\cap\{z=0\}\) maps to \(B_r^4\cap\{u=0\}\).

\begin{definition}\label{def:surface-connected-sum}
Let \(\mathcal{X}\) be an oriented \(4\)-orbifold.
Let \(S\) be an oriented two-dimensional connected component of the set of points with cyclic isotropy of order \(q\geq2\).
Choose an orientation of \(\ell_\varepsilon\).
Choose cyclic charts centered at interior points of \(S\) and \(\ell_\varepsilon\) compatible with their oriented normal disk bundles in the underlying spaces.
In these charts, \((u,w)=(z^q,w)\) are smooth coordinates.
For sufficiently small \(r>0\), remove the interiors of the copies of \(\widetilde B_{q,r}\sslash C_q\) in \(\mathcal{X}\) and \(\mathcal{P}_{\varepsilon,q}\).
Identify their boundaries by the map induced by
\[
(z,w)\longmapsto(\overline z,w).
\]
We call the resulting orbifold the \textit{orbifold connected sum} of \(\mathcal{X}\) and \(\mathcal{P}_{\varepsilon,q}\) along \(S\) and \(\ell_\varepsilon\).
We denote it by \(\mathcal{X}\mathbin{\#_{(S,q)}}\mathcal{P}_{\varepsilon,q}\).
\end{definition}

The orbifold diffeomorphism type of the connected sum in Definition~\ref{def:surface-connected-sum} is independent of the choices of points, oriented cyclic charts, and radius.
In each summand, join the two chosen points by an embedded arc in the interior of the singular surface.
Choose a closed disk neighborhood of this arc contained in the interior of the surface.
Since the disk is contractible, its tubular neighborhood in the orbifold is orbifold diffeomorphic to the product of the disk and \(D_z^2\sslash C_q\).
Choose an isotopy of the disk supported in its interior that sends one chosen point to the other.
This isotopy lifts to a \(C_q\)-equivariant isotopy by fixing the normal coordinate.

Suppose that the two charts are centered at the same point.
Let \(H\) be a \(C_q\)-equivariant lift of the transition map between the charts.
The isotopy of germs \(x\mapsto t^{-1}H(tx)\) for \(0<t\leq1\) extends smoothly to \(DH(0)\) at \(t=0\).
By equivariance, \(DH(0)\) preserves the tangent and normal planes.
Its restrictions to these planes belong to \(GL^+(2,\R)\times\C^\times\) for \(q>2\) and \(GL^+(2,\R)\times GL^+(2,\R)\) for \(q=2\).
Since these groups are connected, \(H\) is equivariantly isotopic to the identity as a germ.

For \(t>0\), the equivariant dilation \((z,w)\mapsto(t^{1/q}z,tw)\) carries \(\widetilde B_{q,r}\) onto \(\widetilde B_{q,tr}\).
This dilation commutes with \((z,w)\mapsto(\overline z,w)\).
Thus the dilations on the two summands respect the gluing maps.
After shrinking the balls if necessary, we extend the preceding isotopies to ambient isotopies supported in the chosen charts by equivariant isotopy extension \cite[Theorem~8.3]{kankaanrinta2007equivariant}.
The extensions agree with the local isotopies on open neighborhoods of the balls.
The induced diffeomorphisms of the complements respect the gluing maps and give an orientation-preserving orbifold diffeomorphism between the connected sums.

In the chosen coordinates, the gluing map on the underlying spaces is the restriction of
\[
(u,w)\longmapsto(\overline u,w)
\]
to the sphere of radius \(r\).
It reverses the orientation of the sphere and fixes the circle \(u=0\) pointwise.
With the surfaces regarded as unoriented, the underlying pair is
\[
\bigl(|\mathcal{X}|\#\CP^2_\varepsilon,S\#\ell_\varepsilon\bigr).
\]
The orientation of \(S\) extends over the punctured projective line with the orientation of \(-\ell_\varepsilon\).
The resulting oriented surface is \(S\#(-\ell_\varepsilon)\).
Let \(z'\) and \(u'=(z')^q\) be the normal coordinates on the projective summand.
The coordinates \(\overline{z'}\) and \(\overline{u'}\) induce the normal orientation determined by the orientation of \(-\ell_\varepsilon\).
The gluing identifies these coordinates with \(z\) and \(u\), respectively.
Thus the normal framings determined by \(u\) and \(\overline{u'}\) agree along the gluing circle.

\subsection{The diagrammatic move}

Give the incoming \(S^3\) its standard orientation.
Orient the trace so that
\[
\orbpartial\mathcal{X}(D)=(-S^3)\sqcup\mathcal{O}(D).
\]
Choose an orientation of each component \(K\) of \(D\).
Orient the core disk so that its boundary orientation agrees with the orientation of \(K\).
Orient the cocore disk so that the core and cocore intersect with sign \(+1\).
Choose the handle coordinates \((z,w)\) compatible with these orientations.
For an oriented cocore disk \(\Delta\), orient \(\partial\Delta\) by the outward-normal-first convention.
Orient the normal plane of \(\Delta\) by the ambient orientation and the orientation of \(\Delta\).
A meridian \(\mu_K\) of \(K\) is \textit{positive} if \(\operatorname{lk}(\mu_K,K)=+1\).
The orientations of the link components and cocore disks are chosen only for the calculations below.

\begin{definition}\label{def:euler-stabilization}
Let \((K;n,q)\) be a component of \(D\) with \(q>1\).
Choose an orientation of \(K\).
Choose a parametrized \(3\)-ball \(B=D^2\times[-1,1]\) in \(S^3\) such that
\[
D\cap B=K\cap B=\{0\}\times[-1,1].
\]
Let \(\mu_K=\{(z,0)\mid |z|=1/2\}\subset B\).
Orient \(\mu_K\) as a positive meridian of \(K\).
For \(\varepsilon\in\{-1,1\}\), a \textit{Euler stabilization} of sign \(\varepsilon\) is the replacement
\begin{equation}
(K;n,q)
\longmapsto
(K;n+\varepsilon,1)\cup(\mu_K;\varepsilon,q).
\label{eq:euler-move}
\end{equation}
The change in the framing of \(K\) is supported on \(K\cap B\).
\end{definition}

Reversing the orientation of \(K\) reverses the orientation of \(\mu_K\).
The unoriented labeled framed link is unchanged.
An \textit{inverse Euler stabilization} is the reverse of the local replacement in \eqref{eq:euler-move}.

After forgetting the labels, the replacement in \eqref{eq:euler-move} is a blow-up in the smooth Kirby calculus.
It is realized by a split smooth stabilization and a handle slide, up to framed isotopy \cite[Section~5.1, Figure~5.17]{gompfstipsicz1999}.

\begin{proposition}\label{prop:euler-realization}
Let \((K;n,q)\) be a component of \(D\) with \(q>1\).
Let \(D_K^\varepsilon\) be obtained from \(D\) by a Euler stabilization of sign \(\varepsilon\) on this component.
Let \(\Delta_K\) be the cocore disk of the handle attached along \(K\) in \(\mathcal{X}(D)\).
There is an orientation-preserving orbifold diffeomorphism
\begin{equation}
\Psi_{K,\varepsilon}\colon
\mathcal{X}(D_K^\varepsilon)
\longrightarrow
\mathcal{X}(D)\mathbin{\#_{(\Delta_K,q)}}\mathcal{P}_{\varepsilon,q}.
\label{eq:euler-trace}
\end{equation}
This diffeomorphism is the identity on the incoming boundary and on neighborhoods of all other singular cocore disks.
\end{proposition}

\begin{proof}
Use the coordinates \((u,w)=(z^q,w)\) on the underlying space of the handle attached along \(K\).
In these coordinates, \(\Delta_K=\{u=0\}\).
The \(w\)-disk has the orientation of \(\Delta_K\) chosen above.
For \(\varepsilon=-1\), perform the complex blow-up at the origin in the coordinates \((u,w)\).
For \(\varepsilon=1\), perform the complex blow-up at the origin in the coordinates \((\overline u,w)\).
In both cases, orient the resulting manifold so that the blow-down map preserves orientation away from the exceptional sphere.
In the smooth Kirby calculus, the blow-up changes the framing of \(K\) to \(n+\varepsilon\) and adds an \(\varepsilon\)-framed meridian \(\mu_K\) of \(K\) \cite[Section~5.1, Figure~5.17]{gompfstipsicz1999}.
Choose \(\mu_K\) as in Definition~\ref{def:euler-stabilization}.

The blow-up of \(D_u^2\times D_w^2\) decomposes into two \(2\)-handles corresponding to the directions \(|w|\leq|u|\) and \(|u|\leq|w|\).
The first handle is attached along \(K\).
Write the second handle as \(D_p^2\times D_v^2\).
For \(\varepsilon=-1\), the blow-down map on the second handle is given by
\[
(u,w)=(pv,v).
\]
For \(\varepsilon=1\), it is given by
\[
(u,w)=(p\overline v,v).
\]
The attaching region \(S_p^1\times D_v^2\) of the second handle is identified with the belt region of the first handle.
The core of the second handle and the cocore of the first handle form the exceptional sphere of self-intersection number \(\varepsilon\).
Thus the second handle is attached along \(\mu_K\) with framing \(\varepsilon\) \cite[Example~4.6.2, p.~130]{gompfstipsicz1999}.
The closure of the inverse image of \(\{u=0,\ w\ne0\}\) is
\[
\Delta_{\mathrm{new}}=\{p=0\}\times D_v^2.
\]
Thus the proper transform of \(\Delta_K\) is the cocore disk \(\Delta_{\mathrm{new}}\).
Equip the blow-up with an orbifold structure whose isotropy order is \(q\) along \(\Delta_{\mathrm{new}}\) and \(1\) elsewhere.
The second handle is given by
\[
(D_\xi^2\times D_v^2)\sslash C_q,
\qquad
\zeta_q\cdot(\xi,v)=(\zeta_q\xi,v),
\qquad
p=\xi^q.
\]
Since the first handle is disjoint from \(\Delta_{\mathrm{new}}\), it is a smooth \(2\)-handle.
The resulting orbifold trace is \(\mathcal{X}(D_K^\varepsilon)\).
On the belt region \(D_p^2\times S_v^1\), the blow-down map is given by
\[
(p,v)\longmapsto(pv^{-\varepsilon},v).
\]
Orient \(\Delta_{\mathrm{new}}\) by the \(v\)-coordinate.
The restriction of the blow-down map to \(\partial\Delta_{\mathrm{new}}\) preserves the boundary orientations of \(\partial\Delta_{\mathrm{new}}\) and \(\partial\Delta_K\).

The smooth blow-up replaces a ball centered at an interior point of \(\Delta_K\) by the complement of an open ball in \(\CP^2_\varepsilon\) \cite[Section~2.2, pp.~43--45]{gompfstipsicz1999}.
The proper transform of the disk in this ball corresponds to the punctured projective line \(\ell_\varepsilon\).
Choose the identification so that the gluing map on the underlying spaces is the one in Definition~\ref{def:surface-connected-sum}.
Put
\[
T=\Delta_K\#(-\ell_\varepsilon).
\]
We obtain an orientation-preserving diffeomorphism of pairs
\[
g\colon
\bigl(|\mathcal{X}(D_K^\varepsilon)|,\Delta_{\mathrm{new}}\bigr)
\longrightarrow
\bigl(|\mathcal{X}(D)|\#\CP^2_\varepsilon,T\bigr).
\]
This diffeomorphism is the identity on the incoming boundary and on neighborhoods of all other singular cocore disks.
On the outgoing boundary, \(g\) agrees with the blow-down map under the identification of the outgoing boundary of the connected sum with \(|\mathcal{O}(D)|\).

The orbifold structures along \(\Delta_{\mathrm{new}}\) and \(T\) are obtained from their normal disk bundles by local cyclic covers \cite[Section~2(i)]{kronheimermrowka1995surfaces}.
Since both disks are contractible, choose complex trivializations of their normal bundles compatible with the cyclic charts.
Choose tubular neighborhoods compatible with the outgoing boundaries.
By normal linearization, polar decomposition, and isotopy extension, isotope \(g\) through diffeomorphisms of pairs so that it is complex linear on the normal disks in sufficiently small tubular neighborhoods.
The isotopy preserves the outgoing boundary and leaves \(g\) unchanged outside a tubular neighborhood of \(\Delta_{\mathrm{new}}\) disjoint from the incoming boundary and the other singular disks.
In the chosen trivializations, the map on the normal disks is multiplication by a smooth map \(a\colon\Delta_{\mathrm{new}}\to\C^\times\).
Since \(\Delta_{\mathrm{new}}\) is simply connected, \(a\) admits a smooth \(q\)-th root.
Thus the modified map admits a \(C_q\)-equivariant lift on a neighborhood of \(\Delta_{\mathrm{new}}\).
We obtain an orbifold diffeomorphism \(\Psi_{K,\varepsilon}\) inducing the same peripheral homomorphism as \(g\).

Let \(\iota_\varepsilon\) be the identification of the outgoing boundary of the connected sum with \(\mathcal{O}(D)\) induced by the identity on the outgoing collar of \(\mathcal{X}(D)\).
Define the orbifold diffeomorphism \(\phi_{K,\varepsilon}\colon\mathcal{O}(D_K^\varepsilon)\to\mathcal{O}(D)\) by
\begin{equation}
\phi_{K,\varepsilon}
=\iota_\varepsilon\circ
\Psi_{K,\varepsilon}\big|_{\partial_+\mathcal{X}(D_K^\varepsilon)}.
\label{eq:euler-marking}
\end{equation}
\end{proof}

In particular, Euler stabilization preserves the orbifold diffeomorphism type of the outgoing boundary.

\subsection{The relative normal Euler number}

Let \(\mathcal{W}\) be an orbifold trace with outgoing boundary \(\mathcal{O}\).
Let \(\Delta\) be a cocore disk of isotropy order \(q\) in \(\mathcal{W}\).
Orient \(\gamma=\partial\Delta\) and give \(\Delta\) the corresponding orientation.
Equip \(|\mathcal{W}|\) with the smooth structure defined by \eqref{eq:quotient-normal-coordinate}.
Let \(\nu\Delta\) be the oriented normal bundle of \(\Delta\) in \(|\mathcal{W}|\).
Its unit circle bundle \(S(\nu\Delta)\) is a solid torus.
Put \(T_\Delta=S(\nu\Delta)|_\gamma\).
By radial projection in the handle coordinates, \(T_\Delta\) is identified with the boundary of a tubular neighborhood of \(\gamma\) in \(|\mathcal{O}|\).
Give \(T_\Delta\) the boundary orientation of this tubular neighborhood.
Let \(\mu\) be the class of a positively oriented fiber of \(T_\Delta\to\gamma\).
Let \(\lambda_\Delta\) be the generator of
\[
\ker\bigl(H_1(T_\Delta;\Z)\longrightarrow H_1(S(\nu\Delta);\Z)\bigr)
\]
that maps to the oriented class of \(\gamma\) under the bundle projection.
Thus \(\mu\cdot\lambda_\Delta=1\).

Let \(\tau=(\tau_1,\tau_2)\) be an oriented framing of \(\nu\Delta|_\gamma\).
Let \(e(\nu\Delta,\tau_1)\in H^2(\Delta,\partial\Delta;\Z)\) be the relative Euler class determined by \(\tau_1\).
Define the relative Euler number by
\[
e_{\mathrm{rel}}(\Delta;\tau)
=
\left\langle e(\nu\Delta,\tau_1),[\Delta,\partial\Delta]\right\rangle.
\]
In an oriented trivialization over the disk, this integer is the winding number of \(\tau_1\) along \(\gamma\).
The section \(\widehat\tau_1\) obtained by normalizing \(\tau_1\) therefore represents
\[
[\widehat\tau_1]=\lambda_\Delta+e_{\mathrm{rel}}(\Delta;\tau)\mu
\quad\text{in }H_1(T_\Delta;\Z).
\]

An orbifold diffeomorphism carrying one singular circle to another induces an isomorphism on the first homology of their peripheral tori.
Restrict the diffeomorphism to the boundary of a sufficiently small tubular neighborhood of the first circle.
Project its image radially onto the boundary of a tubular neighborhood of the second circle.
The induced isomorphism is independent of the choice of tubular neighborhoods under the radial identifications.
If the diffeomorphism preserves the orientations of the orbifolds and the circles, it sends the positive meridian to the positive meridian.
The induced isomorphism modulo the meridian classes preserves the oriented classes of the circles.

\begin{definition}\label{def:relative-euler}
For \(i=0,1\), let \(\Delta_i\) be a singular cocore disk in \(\mathcal{X}(D_i)\).
Put \(\gamma_i=\partial\Delta_i\).
Let \(f\colon\mathcal{O}(D_0)\to\mathcal{O}(D_1)\) be an orientation-preserving orbifold diffeomorphism such that \(f(\gamma_0)=\gamma_1\).
Orient the circles so that \(f\) preserves their orientations.
Give \(\Delta_i\) the orientation determined by \(\gamma_i\).
Let \(\mu_i\) be the class of a positively oriented fiber of \(T_{\Delta_i}\to\gamma_i\).
Let \(f_*\colon H_1(T_{\Delta_0};\Z)\to H_1(T_{\Delta_1};\Z)\) be the induced peripheral homomorphism.
The \textit{relative normal Euler number} \(k_f(\Delta_0,\Delta_1)\) is the unique integer \(k\) satisfying
\begin{equation}
f_*(\mu_0)=\mu_1,
\qquad
f_*(\lambda_{\Delta_0})=\lambda_{\Delta_1}-k\mu_1.
\label{eq:relative-euler-defect}
\end{equation}
\end{definition}

The relative normal Euler number is unchanged under simultaneous reversal of the orientations of \(\gamma_0\) and \(\gamma_1\).

For \(i=0,1\), let \(\tau_i=(\tau_{i,1},\tau_{i,2})\) be an oriented framing of \(\nu\Delta_i|_{\gamma_i}\).
The framings \(\tau_0\) and \(\tau_1\) \textit{correspond under} \(f\) if
\[
f_*([\widehat{\tau}_{0,1}])=[\widehat{\tau}_{1,1}].
\]
For corresponding framings, \eqref{eq:relative-euler-defect} gives
\[
k_f(\Delta_0,\Delta_1)
=
e_{\mathrm{rel}}(\Delta_0;\tau_0)-e_{\mathrm{rel}}(\Delta_1;\tau_1).
\]
By Lemma~\ref{lem:frontier-linearization}, \(f_*\) agrees with the homomorphism induced by the normal derivatives of local equivariant lifts of \(f\).

\begin{proposition}\label{prop:euler-slope}
Let \(D_K^\varepsilon\) and \(\Delta_K\) be as in Proposition~\ref{prop:euler-realization}.
Let \(\Delta_{\mathrm{new}}\) be the cocore disk of the handle attached along \(\mu_K\) in \(\mathcal{X}(D_K^\varepsilon)\).
Let \(\phi_{K,\varepsilon}\colon\mathcal{O}(D_K^\varepsilon)\to\mathcal{O}(D)\) be the orbifold diffeomorphism in \eqref{eq:euler-marking}.
Choose orientations of \(\partial\Delta_K\) and \(\partial\Delta_{\mathrm{new}}\) so that \(\phi_{K,\varepsilon}\) preserves their orientations.
Give the two disks the orientations determined by their boundaries.
Let \(\mu_{\mathrm{new}}\) and \(\mu_{\mathrm{old}}\) be the positive meridian classes of \(\partial\Delta_{\mathrm{new}}\) and \(\partial\Delta_K\), respectively.
Then
\begin{equation}
\begin{aligned}
(\phi_{K,\varepsilon})_*(\mu_{\mathrm{new}})&=\mu_{\mathrm{old}},\\
(\phi_{K,\varepsilon})_*(\lambda_{\Delta_{\mathrm{new}}})
&=
\lambda_{\Delta_K}-\varepsilon\mu_{\mathrm{old}}.
\end{aligned}
\label{eq:euler-slope}
\end{equation}
For any boundary framings \(\tau_{\mathrm{new}}\) and \(\tau_{\mathrm{old}}\) of \(\nu\Delta_{\mathrm{new}}\) and \(\nu\Delta_K\) corresponding under \(\phi_{K,\varepsilon}\), we have
\[
e_{\mathrm{rel}}(\Delta_{\mathrm{new}};\tau_{\mathrm{new}})
=
e_{\mathrm{rel}}(\Delta_K;\tau_{\mathrm{old}})+\varepsilon.
\]
\end{proposition}

\begin{proof}
First suppose that the orientations of \(\Delta_K\) and \(\Delta_{\mathrm{new}}\) agree with those determined by the \(w\)- and \(v\)-coordinates, respectively.
By the proof of Proposition~\ref{prop:euler-realization}, \((\phi_{K,\varepsilon})_*\) agrees with the homomorphism induced by the map
\[
(p,v)\longmapsto(pv^{-\varepsilon},v),
\qquad |v|=1.
\]
A positive \(p\)-circle at fixed \(v\) represents \(\mu_{\mathrm{new}}\) and its image represents \(\mu_{\mathrm{old}}\).
A positive \(v\)-circle at fixed \(p\ne0\) represents \(\lambda_{\Delta_{\mathrm{new}}}\).
Its image winds once in the \(w\)-coordinate and \(-\varepsilon\) times in the \(u\)-coordinate.
This gives \eqref{eq:euler-slope}.

Reversing the orientations of both disks changes the signs of all four classes in \eqref{eq:euler-slope}.
Thus \eqref{eq:euler-slope} holds for either choice of orientations.
By Definition~\ref{def:relative-euler}, we have
\[
k_{\phi_{K,\varepsilon}}
(\Delta_{\mathrm{new}},\Delta_K)=\varepsilon.
\]
For corresponding boundary framings, we obtain
\[
e_{\mathrm{rel}}(\Delta_{\mathrm{new}};\tau_{\mathrm{new}})
=
e_{\mathrm{rel}}(\Delta_K;\tau_{\mathrm{old}})+\varepsilon.
\]
\end{proof}

\section{Moves preserving the outgoing orbifold}
\label{sec:soundness}

In this section, we prove that the orbifold Kirby moves preserve the orbifold diffeomorphism type of the outgoing boundary.

\begin{proposition}\label{prop:allowed-slide}
Let \(K_i\) and \(K_j\) be distinct components of a labeled framed link.
Assume that the label of \(K_j\) is \(1\).
A framed handle slide of \(K_i\) over \(K_j\) is realized by an orientation-preserving orbifold diffeomorphism of traces.
The sliding component retains its label.
\end{proposition}

\begin{proof}
Attach the smooth \(2\)-handle along \(K_j\) first.
The outgoing boundary is a smooth \(3\)-manifold.
The attaching region of \(\mathcal{H}_{q_i}\) is a smooth solid torus for every \(q_i\geq1\).
After surgery on \(K_j\), its framed push-off bounds a disk in the belt region.
The usual framed isotopy across this disk gives the handle slide of \(K_i\) over \(K_j\).
This isotopy is disjoint from the attaching regions of the other handles.
Attaching \(\mathcal{H}_{q_i}\) before and after the isotopy gives orbifold diffeomorphic traces.
The label \(q_i\) is unchanged.
\end{proof}

\begin{remark}
For a component labeled by \(q>1\), the disk in the belt region \(\mathcal{B}_q\) bounded by the framed push-off intersects the singular core circle in one point.
The usual isotopy across this disk passes through the singular set.
Since the attaching region is smooth, this isotopy cannot be an orbifold isotopy.
We therefore allow handle slides only over components labeled by \(1\).
\end{remark}

\begin{definition}\label{def:diagram-equivalence}
An \textit{orbifold Kirby move} is one of the following operations.
\begin{enumerate}[label=\textnormal{(O\arabic*)}]
\item A label-preserving framed isotopy.
\item A split smooth \(\pm1\)-stabilization.
\item A Euler stabilization.
\item A handle slide over a component labeled by \(1\).
\end{enumerate}
Two labeled framed links are \textit{equivalent} if a finite sequence of these moves and their inverses relates them.
\end{definition}

\begin{proposition}\label{prop:soundness}
Let \(D_0\) and \(D_1\) be equivalent diagrams.
Then there is an orientation-preserving orbifold diffeomorphism from \(\mathcal{O}(D_0)\) to \(\mathcal{O}(D_1)\).
\end{proposition}

\begin{proof}
A label-preserving framed isotopy extends over \(S^3\times[0,1]\), relative to the incoming boundary.
Together with the identity on each cyclic orbifold handle, this extension induces an orientation-preserving orbifold diffeomorphism of the traces.
The moves \textnormal{(O2)}, \textnormal{(O3)}, and \textnormal{(O4)} induce orientation-preserving orbifold diffeomorphisms of the outgoing boundaries by \eqref{eq:kirby-stabilization-trace}, Proposition~\ref{prop:euler-realization}, and Proposition~\ref{prop:allowed-slide}, respectively.
The result follows by composing these diffeomorphisms of the outgoing boundaries and their inverses.
\end{proof}

\begin{remark}
A handle slide in \textnormal{(O4)} preserves the label of the sliding component.
In Euler stabilization, the label of the original component is transferred to its meridian.
\end{remark}

\section{Comparison in the exterior of an unlink}
\label{sec:unlink-exterior}

In this section, we use Euler stabilization to arrange that the components with nontrivial labels form an unlink.
We then drill the singular circles and compare the smooth framed links in the unlink exterior.

\subsection{Moving the labels to meridians}

\begin{proposition}\label{prop:labels-to-unlink}
Let \(D\) be a labeled framed link with \(r>0\) components with labels greater than \(1\).
Denote the labels of these components by \(q_1,\ldots,q_r\).
Choose pairwise disjoint \(3\)-balls as in Definition~\ref{def:euler-stabilization}, one for each of these components.
Perform a positive Euler stabilization in each ball.
The resulting diagram has the form
\[
\widehat D=L\sqcup U,
\qquad
U=U_1\sqcup\cdots\sqcup U_r,
\]
with the following properties.
\begin{enumerate}[label=\textnormal{(\roman*)}]
\item Every component of \(L\) has label \(1\).
\item The ordered sublink \(U\) is an unlink.
The component \(U_j\) has framing \(+1\) and label \(q_j\).
\item There are pairwise disjoint disks \(E_j\subset S^3\) with \(\partial E_j=U_j\).
The link \(L\) contains pairwise distinct components \(A_1,\ldots,A_r\) such that, for each \(j\),
\[
E_j\cap A_j=\{p_j\},
\qquad
E_j\cap(L\setminus A_j)=\varnothing,
\]
where \(p_j\in\Int E_j\) is a transverse intersection point.
\end{enumerate}
\end{proposition}

\begin{proof}
For each \(j\), let \(A_j\) be the original component and \(U_j\) the meridian added by Euler stabilization.
By \eqref{eq:euler-move}, the component \(A_j\) has label \(1\), and \(U_j\) has framing \(+1\) and label \(q_j\).
Thus every component of \(L\) has label \(1\).
Each \(U_j\) bounds a disk \(E_j\) in the chosen ball.
The disk \(E_j\) intersects \(A_j\) transversely in one point and is disjoint from \(L\setminus A_j\).
Since the balls are pairwise disjoint, the disks are pairwise disjoint.
Thus \(U\) is an unlink.
\end{proof}

\begin{lemma}\label{lem:two-sided-euler-change}
Let \(g\colon\mathcal{O}(D_0)\to\mathcal{O}(D_1)\) be an orientation-preserving orbifold diffeomorphism.
For \(i=0,1\), let \(\Delta_i\subset\mathcal{X}(D_i)\) be singular cocore disks satisfying \(g(\partial\Delta_0)=\partial\Delta_1\).
Let \(D_i'\) be obtained from \(D_i\) by a Euler stabilization of sign \(\varepsilon_i\) on the component corresponding to \(\Delta_i\).
Let \(\Delta_i'\) be the resulting singular cocore disk and \(\phi_i\colon\mathcal{O}(D_i')\to\mathcal{O}(D_i)\) the orbifold diffeomorphism in \eqref{eq:euler-marking}.
Then
\[
k_{\phi_1^{-1}\circ g\circ\phi_0}(\Delta_0',\Delta_1')
=
k_g(\Delta_0,\Delta_1)+\varepsilon_0-\varepsilon_1.
\]
In particular, if \(\varepsilon_0=\varepsilon_1\), the relative normal Euler number is unchanged.
\end{lemma}

\begin{proof}
Orient the boundary circles so that \(g\) and \(\phi_i\) preserve their orientations.
Let \(\mu_i\) and \(\mu_i'\) be the positive meridian classes of \(\partial\Delta_i\) and \(\partial\Delta_i'\), respectively.
By Proposition~\ref{prop:euler-slope},
\[
(\phi_i)_*(\mu_i')=\mu_i,
\qquad
(\phi_i)_*(\lambda_{\Delta_i'})
=\lambda_{\Delta_i}-\varepsilon_i\mu_i.
\]
By Definition~\ref{def:relative-euler},
\[
g_*(\mu_0)=\mu_1,
\qquad
g_*(\lambda_{\Delta_0})
=\lambda_{\Delta_1}-k_g(\Delta_0,\Delta_1)\mu_1.
\]
Consequently,
\[
\begin{aligned}
(\phi_1^{-1}\circ g\circ\phi_0)_*(\lambda_{\Delta_0'})
&=(\phi_1^{-1})_*
\bigl(\lambda_{\Delta_1}-(k_g(\Delta_0,\Delta_1)+\varepsilon_0)\mu_1\bigr)\\
&=\lambda_{\Delta_1'}
-(k_g(\Delta_0,\Delta_1)+\varepsilon_0-\varepsilon_1)\mu_1'.
\end{aligned}
\]
The same composition sends \(\mu_0'\) to \(\mu_1'\).
The formula follows from Definition~\ref{def:relative-euler}.
\end{proof}

\subsection{Drilling the singular circles}

Let \(\widehat D=L\sqcup U\) be as in Proposition~\ref{prop:labels-to-unlink}.
Let \(N(U)=\bigsqcup_{j=1}^r N(U_j)\) be a closed tubular neighborhood of \(U\) disjoint from \(L\).
Put \(M_U=S^3\setminus\Int N(U)\).
Denote by \((M_U)_L\) the manifold obtained by surgery on \(L\) in \(M_U\).
Orient each \(U_j\).
Let \(m_j,\ell_j\in H_1(\partial N(U_j);\Z)\) be the classes of its positive meridian and oriented preferred longitude, respectively.
Orient \(\partial N(U_j)\) as the boundary of \(N(U_j)\), so that \(m_j\cdot\ell_j=1\).
Put \(s_j=\ell_j+m_j\).

\begin{lemma}\label{lem:drilling-singular-circles}
Let \(\Delta_j\) be the singular cocore disk corresponding to \(U_j\).
Removing open orbifold tubular neighborhoods of the singular circles from \(\mathcal{O}(\widehat D)\) gives a smooth \(3\)-manifold.
There is an orientation-preserving diffeomorphism from this manifold to \((M_U)_L\).
The induced homomorphism on the first homology of the \(j\)-th boundary torus satisfies
\[
\lambda_{\Delta_j}\longmapsto -m_j,
\qquad
\mu_j\longmapsto s_j,
\]
where \(\partial\Delta_j\) is oriented so that its positive meridian class \(\mu_j\) maps to \(s_j\).
\end{lemma}

\begin{proof}
Perform the surgeries on the components of \(L\) first.
Removing tubular neighborhoods of the singular core circles of \(\mathcal{B}_{q_j}\) recovers \((M_U)_L\) up to orientation-preserving diffeomorphism \cite[Sections~5.2 and 5.3]{gompfstipsicz1999}.
In the quotient coordinates \((u,w)=(z^{q_j},w)\), the \(u\)-circle is identified with \(s_j\), and the \(w\)-circle is identified with \(m_j\) up to sign.
Orient \(\partial\Delta_j\) so that \(\mu_j\) maps to \(s_j\).
Since \(\mu_j\cdot\lambda_{\Delta_j}=1\) and \(s_j\cdot m_j=-1\), the image of \(\lambda_{\Delta_j}\) is \(-m_j\).
\end{proof}

Let \(\mathcal{V}_0,\mathcal{V}_1\) be oriented \(3\)-orbifolds.
For \(i=0,1\), let \(\gamma_i\subset\mathcal{V}_i\) be an oriented singular circle of isotropy order \(q\).
Choose small closed tubular neighborhoods \(N_i\) of \(\gamma_i\) and put \(T_i=\partial N_i\).

\begin{lemma}\label{lem:frontier-linearization}
Let \(F\colon\mathcal{V}_0\to\mathcal{V}_1\) be an orientation-preserving orbifold diffeomorphism with \(F(\gamma_0)=\gamma_1\).
Then the peripheral homomorphism
\[
F_*\colon H_1(T_0;\Z)\longrightarrow H_1(T_1;\Z)
\]
agrees with the homomorphism induced by the normal derivatives of local equivariant lifts of \(F\).
\end{lemma}

\begin{proof}
Identify each \(T_i\) with the torus of unit normal directions by radial projection in the chosen tubular coordinates.
For sufficiently small \(r>0\), let \(N_{0,r}\subset\Int N_0\) be the closed tubular neighborhood of \(\gamma_0\) of radius \(r\).
Put \(N_{1,r}=F(N_{0,r})\subset\Int N_1\).

Over an interval in \(\gamma_0\), write a local equivariant lift of \(F\) as
\[
\widetilde F(z,t)=(H(z,t),B(z,t)),
\qquad H(0,t)=0.
\]
Set \(A(t)=D_zH(0,t)\).
Since \(\widetilde F\) is an equivariant diffeomorphism, \(A(t)\) is invertible and intertwines the isotropy actions.
For \(r>0\), restriction to \(\partial N_{0,r}\) followed by radial projection defines a map \(G_r\colon T_0\to T_1\).
For \(|z|=1\), this map is given locally by
\[
G_r([z],t)=
\left(
\left[\frac{H(rz,t)}{|H(rz,t)|}\right],
B(rz,t)
\right).
\]
Since \(H(0,t)=0\), the map \(r^{-1}H(rz,t)\) extends smoothly to \(r=0\) with value \(A(t)z\).
Thus \(G_r\) converges in \(C^1\) as \(r\to0^+\) to the map \(G_0\colon T_0\to T_1\) given locally by
\[
G_0([z],t)=
\left(
\left[\frac{A(t)z}{|A(t)z|}\right],
B(0,t)
\right).
\]

The map \(G_0\) is a diffeomorphism since \(F|_{\gamma_0}\) is a diffeomorphism and \(A(t)\) is invertible for every \(t\).
Since \(G_r\) converges to \(G_0\) in \(C^1\) and \(T_0\) is compact, \(G_r\) is a diffeomorphism for all sufficiently small \(r>0\).
Consequently, radial projection restricts to a diffeomorphism from \(\partial N_{1,r}\) to \(T_1\).
The family \(G_s\) for \(0\leq s\leq r\) gives a homotopy between \(G_0\) and \(G_r\).
Thus \(G_0\) and \(G_r\) induce the same homomorphism on first homology.
\end{proof}

\begin{proposition}\label{prop:boundary-relative-drilling}
For \(i=0,1\), let \(\widehat D_i=L_i\sqcup U_i\) be as in Proposition~\ref{prop:labels-to-unlink}.
Write \(U_i=U_{i1}\sqcup\cdots\sqcup U_{ir}\), and let \(\Delta_{ij}\subset\mathcal{X}(\widehat D_i)\) be the singular cocore disk corresponding to \(U_{ij}\).
Let \(\widehat f\colon\mathcal{O}(\widehat D_0)\to\mathcal{O}(\widehat D_1)\) be an orientation-preserving orbifold diffeomorphism.
Index the components so that \(\widehat f(\partial\Delta_{0j})=\partial\Delta_{1j}\) for every \(j\).
Assume that \(k_{\widehat f}(\Delta_{0j},\Delta_{1j})=0\) for every \(j\).
For each \(i\), choose a closed tubular neighborhood \(N(U_i)\) disjoint from \(L_i\) and put
\[
M_i=S^3\setminus\Int N(U_i).
\]
There is a label-preserving framed ambient isotopy carrying each \(U_{0j}\) to \(U_{1j}\) and \(N(U_0)\) to \(N(U_1)\).
For the restriction \(a\colon M_0\to M_1\) of its final map, there is an orientation-preserving diffeomorphism
\[
h\colon (M_0)_{L_0}\longrightarrow (M_1)_{L_1},
\qquad
h|_{\partial M_0}=a|_{\partial M_0}.
\]
\end{proposition}

\begin{proof}
For each \(j\), orient \(\partial\Delta_{0j}\) and \(\partial\Delta_{1j}\) so that \(\widehat f\) preserves their orientations.
Let \(\mu_{ij}\) be the positive meridian class of \(\partial\Delta_{ij}\).
Orient \(U_{ij}\) so that the diffeomorphism in Lemma~\ref{lem:drilling-singular-circles} sends \(\mu_{ij}\) to \(s_{ij}=\ell_{ij}+m_{ij}\).
Here \(m_{ij}\) and \(\ell_{ij}\) are the classes of the positive meridian and oriented preferred longitude of \(U_{ij}\), respectively.
By the same lemma, this diffeomorphism sends \(\lambda_{\Delta_{ij}}\) to \(-m_{ij}\).

The ordered oriented unlinks \(U_0\) and \(U_1\) have the same framings and corresponding labels.
After identifying the two copies of \(S^3\) by an orientation-preserving diffeomorphism, choose a label-preserving framed ambient isotopy carrying each \(U_{0j}\) to \(U_{1j}\) with its chosen orientation.
By uniqueness of tubular neighborhoods, we may choose the isotopy to carry \(N(U_0)\) onto \(N(U_1)\).
The restriction \(a\colon M_0\to M_1\) of its final map carries \(m_{0j}\) to \(m_{1j}\) and \(s_{0j}\) to \(s_{1j}\).

Choose pairwise disjoint sufficiently small closed tubular neighborhoods \(N_{0j}\) of \(\partial\Delta_{0j}\) in the corresponding belt regions.
Put \(N_{1j}=\widehat f(N_{0j})\).
By the proof of Lemma~\ref{lem:frontier-linearization}, radial projection restricts to a diffeomorphism from each \(\partial N_{1j}\) to the boundary of a tubular neighborhood in the corresponding belt region.
The isotopies along the radial directions extend to ambient isotopies whose supports are disjoint from the singular set.
Restricting \(\widehat f\) to the complements of the interiors of these neighborhoods and applying these isotopies and Lemma~\ref{lem:drilling-singular-circles}, we obtain an orientation-preserving diffeomorphism
\[
g\colon (M_0)_{L_0}\longrightarrow (M_1)_{L_1}.
\]
Since \(k_{\widehat f}(\Delta_{0j},\Delta_{1j})=0\), Definition~\ref{def:relative-euler} gives
\[
\widehat f_*(\mu_{0j})=\mu_{1j},
\qquad
\widehat f_*(\lambda_{\Delta_{0j}})=\lambda_{\Delta_{1j}}.
\]
By Lemma~\ref{lem:drilling-singular-circles}, these equalities imply
\[
g_*(s_{0j})=s_{1j},
\qquad
g_*(m_{0j})=m_{1j}.
\]

The classes \(m_{ij}\) and \(s_{ij}\) form a basis of \(H_1(\partial N(U_{ij});\Z)\).
Thus \(a|_{\partial M_0}\circ(g|_{\partial M_0})^{-1}\) induces the identity on the first homology of each boundary torus of \(M_1\).
An orientation-preserving diffeomorphism of a torus acting trivially on first homology is isotopic to the identity.
Using these isotopies, extend this boundary diffeomorphism over disjoint collars in \((M_1)_{L_1}\), with the extension equal to the identity away from the collars.
Postcomposing \(g\) with this extension gives \(h\) satisfying
\[
h|_{\partial M_0}=a|_{\partial M_0}.
\]
\end{proof}

\subsection{The smooth framed links in the exterior}

Let \(M\) be a compact connected oriented smooth \(3\)-manifold with boundary.
For a framed link \(L\subset\Int M\), let \(W_L\) be the manifold with corners obtained from \(M\times[0,1]\) by attaching \(2\)-handles along \(L\times\{1\}\).
Its outgoing boundary is \(M_L\), the manifold obtained by surgery on \(L\) in \(M\).

\begin{lemma}\label{lem:exterior-trace-simply-connected}
Let \(U=U_1\sqcup\cdots\sqcup U_r\subset S^3\) be an unlink.
Let \(E_1,\ldots,E_r\subset S^3\) be pairwise disjoint disks with \(\partial E_j=U_j\).
Let \(N(U)\) be a closed tubular neighborhood of \(U\) and put \(M=S^3\setminus\Int N(U)\).
Let \(L\subset\Int M\) be a framed link, and let \(A_1,\ldots,A_r\) be pairwise distinct components of \(L\).
Suppose that, for each \(j\), the disk \(E_j\) intersects \(A_j\) transversely in exactly one point and is disjoint from \(L\setminus A_j\).
Then \(W_L\) is simply connected.
\end{lemma}

\begin{proof}
By shrinking \(N(U)\) through an ambient isotopy fixing \(L\), we may assume that \(N(U)\cap E_j\) is a collar of \(\partial E_j\) in \(E_j\) for every \(j\).
Put \(P_j=E_j\cap M\).
The disks \(P_1,\ldots,P_r\) are pairwise disjoint and properly embedded in \(M\).
Cutting \(M\) along these disks gives a manifold diffeomorphic to the complement of the interiors of \(r\) disjoint \(3\)-balls in \(S^3\).
This manifold is simply connected.
The manifold \(M\) is recovered by attaching \(r\) three-dimensional \(1\)-handles.
By the Seifert-van Kampen theorem, \(\pi_1(M)\) is freely generated by loops \(x_1,\ldots,x_r\), where \(x_j\) crosses \(P_j\) once and is disjoint from \(P_k\) for \(k\ne j\).

Since \(A_j\) intersects \(P_j\) transversely in exactly one point and is disjoint from \(P_k\) for \(k\ne j\), its homotopy class is conjugate to \(x_j\) or \(x_j^{-1}\).
Thus the classes of \(A_1,\ldots,A_r\) normally generate \(\pi_1(M)\).
By the Seifert-van Kampen theorem, attaching the \(2\)-handles along \(L\) gives
\[
\pi_1(W_L)
\cong
\pi_1(M)/
\langle\!\langle [K]\mid K\text{ is a component of }L\rangle\!\rangle
=1.
\]
\end{proof}

For points \(p,q\) in a space \(X\), let \(\pi_1(X;p,q)\) denote the set of homotopy classes of paths from \(p\) to \(q\), relative to their endpoints.
In particular, \(\pi_1(X;p,p)=\pi_1(X,p)\).

\begin{proposition}\label{prop:relative-kirby-exterior}
Let \(M\) be a compact connected oriented smooth \(3\)-manifold with nonempty boundary, and let \(L_0,L_1\subset\Int M\) be framed links.
Assume that \(W_{L_0}\) and \(W_{L_1}\) are simply connected.
If there is an orientation-preserving diffeomorphism \(h\colon M_{L_0}\to M_{L_1}\) relative to \(\partial M\), then \(L_0\) and \(L_1\) are related in \(\Int M\) by a finite sequence of split \(\pm1\)-stabilizations, handle slides, framed isotopies, and their inverses.
\end{proposition}

\begin{proof}
Choose a base point \(p_j\) on each component of \(\partial M\).
Since \(W_{L_0}\) and \(W_{L_1}\) are simply connected, each set \(\pi_1(W_{L_i};p_1,p_j)\) contains exactly one element.
Thus the unique bijections between the corresponding sets make Diagram~(2) of \cite[p.~120]{habirowidmer2014kirby} commute for every \(j\).
Moreover,
\[
H_4(\pi_1(W_{L_0});\Z)=H_4(1;\Z)=0.
\]
Hence the homological condition in Theorem~2.2 of Habiro and Widmer is satisfied.
Since \(h\) is an orientation-preserving diffeomorphism relative to \(\partial M\), the conclusion follows from \cite[Theorem~2.2]{habirowidmer2014kirby}.
\end{proof}

\section{Proof of the orbifold Kirby calculus}
\label{sec:completeness}

In this section, we prove Theorem~\ref{thm:diagram-completeness} and Corollary~\ref{cor:labeled-pairs}.
Let \(f\colon\mathcal{O}(D_0)\to\mathcal{O}(D_1)\) be an orientation-preserving orbifold diffeomorphism.
Index the singular cocore disks \(\Delta_{ij}\subset\mathcal{X}(D_i)\) so that \(f(\partial\Delta_{0j})=\partial\Delta_{1j}\) for every \(j\).
Orient \(\partial\Delta_{0j}\) and \(\partial\Delta_{1j}\) so that \(f\) preserves their orientations.

\begin{proposition}\label{prop:euler-normalization}
There are finite sequences of Euler stabilizations \(\mathcal E_i\colon D_i\to D_i^E\) for which the following holds.
Let \(\Phi_i^E\colon\mathcal{O}(D_i^E)\to\mathcal{O}(D_i)\) be the composition of the corresponding orbifold diffeomorphisms in \eqref{eq:euler-marking}.
Let \(\Delta_{ij}^E\subset\mathcal{X}(D_i^E)\) be the singular cocore disk satisfying \(\Phi_i^E(\partial\Delta_{ij}^E)=\partial\Delta_{ij}\).
Then the orbifold diffeomorphism
\begin{equation}
f^E=(\Phi_1^E)^{-1}\circ f\circ\Phi_0^E
\label{eq:euler-normalized-map}
\end{equation}
satisfies \(k_{f^E}(\Delta_{0j}^E,\Delta_{1j}^E)=0\) for every \(j\).
\end{proposition}

\begin{proof}
Let \(g\) be an orientation-preserving orbifold diffeomorphism with \(g(\partial\Delta_0)=\partial\Delta_1\), where \(\Delta_0\) and \(\Delta_1\) are singular cocore disks.
A Euler stabilization of sign \(\varepsilon\) on the component corresponding to \(\Delta_0\) produces a singular cocore disk \(\Delta_0'\).
Let \(\phi\) be the corresponding orbifold diffeomorphism in \eqref{eq:euler-marking}.
As in the proof of Lemma~\ref{lem:two-sided-euler-change}, Proposition~\ref{prop:euler-slope} and Definition~\ref{def:relative-euler} give
\[
k_{g\circ\phi}(\Delta_0',\Delta_1)
=
k_g(\Delta_0,\Delta_1)+\varepsilon.
\]
By Proposition~\ref{prop:euler-realization}, \(\phi\) is the identity on neighborhoods of all other singular circles.
Thus the relative normal Euler numbers of the other pairs of singular cocore disks are unchanged.

For each \(j\), put \(d_j=k_f(\Delta_{0j},\Delta_{1j})\).
If \(d_j\ne0\), apply \(|d_j|\) Euler stabilizations of sign \(-\operatorname{sgn}(d_j)\), starting with the component corresponding to \(\Delta_{0j}\).
After the first stabilization, apply each stabilization to the meridian added by the preceding stabilization.
Since each stabilization leaves the relative normal Euler numbers of the other pairs unchanged, the resulting relative normal Euler numbers are all zero.

Let \(\mathcal E_0\colon D_0\to D_0^E\) be the resulting sequence of Euler stabilizations.
Take \(\mathcal E_1\) to be the empty sequence, so that \(D_1^E=D_1\) and \(\Phi_1^E=\operatorname{id}\).
If there are no singular circles, \(\mathcal E_0\) is also empty.
\end{proof}

\begin{proof}[Proof of Theorem~\ref{thm:diagram-completeness}]
The implication from \textnormal{(ii)} to \textnormal{(i)} follows from Proposition~\ref{prop:soundness}.

Conversely, suppose that \textnormal{(i)} holds.
If the singular set is empty, every component of \(D_0\) and \(D_1\) has label \(1\).
In this case, \textnormal{(ii)} follows from Kirby's theorem \cite[Section~1, p.~36]{kirby1978calculus}.
Suppose that the singular set has \(r>0\) components.
By Proposition~\ref{prop:euler-normalization}, there are sequences of Euler stabilizations \(\mathcal E_i\colon D_i\to D_i^E\) such that
\[
k_{f^E}(\Delta_{0j}^E,\Delta_{1j}^E)=0
\]
for every \(j\).

For \(i=0,1\), apply a positive Euler stabilization to each component with a nontrivial label in \(D_i^E\).
Let \(\mathcal P_i\colon D_i^E\to\widehat D_i\) be the resulting sequence of Euler stabilizations.
Let \(\Phi_i^P\colon\mathcal{O}(\widehat D_i)\to\mathcal{O}(D_i^E)\) be the composition of the corresponding orbifold diffeomorphisms in \eqref{eq:euler-marking}.
By Proposition~\ref{prop:labels-to-unlink}, write \(\widehat D_i=L_i\sqcup U_i\), where every component of \(L_i\) has label \(1\) and \(U_i\) is a \(+1\)-framed unlink.
Put
\[
\widehat f=(\Phi_1^P)^{-1}\circ f^E\circ\Phi_0^P.
\]
By Lemma~\ref{lem:two-sided-euler-change}, all the relative normal Euler numbers with respect to \(\widehat f\) remain zero.

Choose closed tubular neighborhoods \(N(U_i)\) of \(U_i\) disjoint from \(L_i\) and put \(M_i=S^3\setminus\Int N(U_i)\).
Apply Proposition~\ref{prop:boundary-relative-drilling} to \(\widehat f\), and let \(a\colon M_0\to M_1\) and \(h\colon (M_0)_{L_0}\to(M_1)_{L_1}\) be the resulting diffeomorphisms.
The ambient isotopy in that proposition gives a label-preserving framed isotopy
\[
\mathcal I_0\colon L_0\sqcup U_0\longrightarrow a(L_0)\sqcup U_1.
\]
Give \(a(L_0)\) the framing induced by \(a\).
Then \(a\) extends over surgery to a diffeomorphism
\[
a_L\colon (M_0)_{L_0}\longrightarrow (M_1)_{a(L_0)}
\]
whose restriction to \(\partial M_0\) is \(a|_{\partial M_0}\).
Since \(h|_{\partial M_0}=a|_{\partial M_0}\), the diffeomorphism
\[
h'=h\circ a_L^{-1}\colon (M_1)_{a(L_0)}\longrightarrow (M_1)_{L_1}
\]
is the identity on \(\partial M_1\).

By Proposition~\ref{prop:labels-to-unlink}, both diagrams satisfy the intersection conditions in Lemma~\ref{lem:exterior-trace-simply-connected}.
These conditions are preserved by the ambient isotopy from \(L_0\sqcup U_0\) to \(a(L_0)\sqcup U_1\).
Applying Lemma~\ref{lem:exterior-trace-simply-connected} to \(a(L_0)\) and \(L_1\) in \(M_1\) gives
\[
\pi_1(W_{a(L_0)})=\pi_1(W_{L_1})=1.
\]
By Proposition~\ref{prop:relative-kirby-exterior}, there is a finite sequence \(\mathcal H\) of split \(\pm1\)-stabilizations, handle slides, framed isotopies, and their inverses in \(\Int M_1\) from \(a(L_0)\) to \(L_1\).

Keep \(U_1\) fixed during \(\mathcal H\).
Assign label \(1\) to every component of the framed links in \(\mathcal H\).
Each stabilization or its inverse adds or removes a \(\pm1\)-framed unknot in a ball in \(\Int M_1\) disjoint from the other components.
Each handle slide is over a component labeled by \(1\).
The framed isotopies extend over \(N(U_1)\) by the identity.
Thus \(\mathcal H\) gives a sequence of orbifold Kirby moves and their inverses from \(a(L_0)\sqcup U_1\) to \(L_1\sqcup U_1=\widehat D_1\).

The inverse Euler stabilizations in the original parametrized balls for \(\mathcal P_1\) now recover \(D_1^E\).
Reversing \(\mathcal E_1\) recovers \(D_1\).
Thus the concatenation
\begin{equation}
\mathcal E_0
*
\mathcal P_0
*
\mathcal I_0
*
\mathcal H
*
\mathcal P_1^{-1}
*
\mathcal E_1^{-1}
\label{eq:global-completeness-sequence}
\end{equation}
gives a sequence of orbifold Kirby moves and their inverses from \(D_0\) to \(D_1\).
This proves \textnormal{(ii)}.
\end{proof}

\begin{remark}\label{rem:completeness-unmarked}
The diffeomorphism \(f\) determines the correspondence between the singular cocore disks and their relative normal Euler numbers.
Theorem~\ref{thm:diagram-completeness} does not guarantee the existence of a sequence of orbifold Kirby moves inducing \(f\).
\end{remark}

\begin{remark}\label{rem:smooth-slides-suffice}
The proof of completeness uses only slides between components labeled by \(1\).
Proposition~\ref{prop:allowed-slide} also allows the sliding component to have a nontrivial label.
\end{remark}

\begin{proof}[Proof of Corollary~\ref{cor:labeled-pairs}]
Given a \(Q\)-labeled pair \((M,L)\), equip \(M\) with the cyclic orbifold structure having isotropy order \(q\) along each component of \(L\) labeled by \(q\).
By \cite[Proposition~2.2]{choi-lee-handles-II}, an orientation- and label-preserving diffeomorphism of pairs implies the existence of an orientation-preserving orbifold diffeomorphism.
Conversely, by the radial isotopies in the proof of Proposition~\ref{prop:boundary-relative-drilling}, an orientation-preserving orbifold diffeomorphism induces an orientation-preserving diffeomorphism of the link exteriors preserving meridian slopes.
Since the isotropy orders are preserved, extending this diffeomorphism over the solid tori gives an orientation- and label-preserving diffeomorphism of pairs.

Proposition~\ref{prop:presentation-existence} gives a diagram for the orbifold associated with each \(Q\)-labeled pair.
Every nontrivial label in this diagram is the isotropy order of a singular circle and hence belongs to \(Q\).
The orbifold Kirby moves and their inverses preserve the multiset of nontrivial labels, so every diagram equivalent to this one also has labels in \(\{1\}\cup Q\).
The statement follows from Theorem~\ref{thm:diagram-completeness}.
\end{proof}

\section{Necessity of Euler stabilization}
\label{sec:euler-necessity}

\begin{proposition}\label{prop:euler-necessary}
For each \(\varepsilon\in\{-1,1\}\), there are two labeled diagrams related by a single Euler stabilization of sign \(\varepsilon\) that cannot be related by moves \textnormal{(O1)}, \textnormal{(O2)}, and \textnormal{(O4)} and their inverses.
\end{proposition}

\begin{proof}
For a labeled diagram \(D\), let \(Y(D)\) be the closed oriented \(3\)-manifold obtained by surgery in \(S^3\) on the framed sublink consisting of all components labeled by \(1\).
A move of type \textnormal{(O1)} restricts to a framed isotopy of this sublink.
A move of type \textnormal{(O2)} induces a split \(\pm1\)-stabilization of this sublink.
A handle slide in \textnormal{(O4)} is over a component labeled by \(1\).
If the sliding component has label \(1\), the move induces a handle slide on the sublink.
If the sliding component has label greater than \(1\), the sublink is unchanged.
Thus \textnormal{(O1)}, \textnormal{(O2)}, and \textnormal{(O4)} and their inverses preserve the oriented diffeomorphism type of \(Y(D)\) \cite[Section~1]{kirby1978calculus}.

Fix \(q>1\), and let \(D\) consist of an unknot \(K\) with framing \(-\varepsilon\) and label \(q\).
A Euler stabilization of sign \(\varepsilon\) gives
\[
D_K^\varepsilon=(K;0,1)\cup(\mu_K;\varepsilon,q).
\]
The sublink of components labeled by \(1\) is empty in \(D\) and consists of the \(0\)-framed unknot \(K\) in \(D_K^\varepsilon\).
Consequently,
\[
Y(D)\cong S^3,
\qquad
Y(D_K^\varepsilon)\cong S^1\times S^2.
\]
Since \(Y(D)\) and \(Y(D_K^\varepsilon)\) are not diffeomorphic, \(D\) and \(D_K^\varepsilon\) cannot be related by moves \textnormal{(O1)}, \textnormal{(O2)}, and \textnormal{(O4)} and their inverses.
\end{proof}

\section{Application}
\label{sec:application}

In this section, we prove Theorem~\ref{thm:13n65-genus} and Corollary~\ref{cor:13n65-infinite-order}.
Write \(S^3_0(K)\) for zero surgery on a knot \(K\subset S^3\) and \(g_4(K)\) for its \textit{smooth four-genus}.

\begin{proof}[Proof of Theorem~\ref{thm:13n65-genus}]
Put \(K=13n_{65}\).
We retain the notation \(K\) for this component in the subsequent diagrams.
Figures~\ref{fig:k13-fr-01}--\ref{fig:k13-fr-10} in Appendix~\ref{app:application-diagrams} give a sequence of orbifold Kirby moves and their inverses from
\[
(K;0,1)\sqcup(U;0,1)\sqcup(m;0,3)
\qquad\text{to}\qquad
(J_{48};0,3).
\]
Here \(U\) is a zero-framed unknot and \(m\) is its meridian.
The knot \(J_{48}\) is represented by the \(48\)-crossing diagram in Figure~\ref{fig:k13-fr-10}.

Apply a positive Euler stabilization to \(m\) as in Figure~\ref{fig:k13-fr-01}.
The component \(m\) now has framing \(+1\) and label \(1\), and its meridian \(v\) has framing \(+1\) and label \(3\).
In Figure~\ref{fig:k13-fr-02}, a blow-up introduces a \((-1)\)-framed meridian \(C\) of \(U\) with label \(1\) and changes the framing of \(U\) to \(-1\).

In Figures~\ref{fig:k13-fr-03}, \ref{fig:k13-fr-04}, \ref{fig:k13-fr-07}, and~\ref{fig:k13-fr-08}, the steps from (a) to (b) and from (c) to (d) are framed isotopies.
In Figure~\ref{fig:k13-fr-03}, blow down \(U\) from (b) to (c).
The disk bounded by \(U\) intersects three strands of \(K\) and one strand each of \(C\) and \(m\).
The blow-down introduces a positive full twist on these five strands.
Since \(|\operatorname{lk}(K,U)|=1\), the framing of \(K\) becomes \(+1\).
The framings of \(C\) and \(m\) become \(0\) and \(+2\), respectively.

In Figure~\ref{fig:k13-fr-04}, a blow-up from (b) to (c) replaces a positive full twist on ten strands by a \((-1)\)-framed unknot \(U\) with label \(1\).
In (c), the disk bounded by \(U\) intersects eight strands of \(K\) and one strand each of \(C\) and \(m\).
Since \(|\operatorname{lk}(K,U)|=2\), the framing of \(K\) changes from \(+1\) to \(-3\).
The framings of \(C\) and \(m\) become \(-1\) and \(+1\), respectively.

Blow down \(C\) as in Figure~\ref{fig:k13-fr-05}.
Since \(|\operatorname{lk}(C,K)|=|\operatorname{lk}(C,U)|=1\), the framings of \(K\) and \(U\) become \(-2\) and \(0\), respectively.
After a framed isotopy, we obtain the diagram on the left in Figure~\ref{fig:k13-fr-06}, in which \(K\sqcup U\) is a Hopf link.
A blow-up introduces a \(+1\)-framed meridian \(B\) of \(K\) with label \(1\) and changes the framing of \(K\) to \(-1\).

In Figure~\ref{fig:k13-fr-07}, blowing down \(K\) introduces a positive full twist on five strands.
The framings of \(U\), \(m\), and \(B\) become \(+1\), \(+2\), and \(+2\), respectively.
In Figure~\ref{fig:k13-fr-08}, blowing down \(U\) introduces a negative full twist on seven strands.
Since \(\operatorname{lk}(U,m)=0\) and \(|\operatorname{lk}(U,B)|=1\), the framing of \(m\) is unchanged and that of \(B\) becomes \(+1\).
In Figure~\ref{fig:k13-fr-09}, blowing down \(B\) introduces a negative full twist on three strands of \(m\) and changes its framing to \(+1\).
After a framed isotopy, we obtain the diagram on the left in Figure~\ref{fig:k13-fr-10}.
The inverse of a positive Euler stabilization takes
\[
(J_{48};+1,1)\sqcup(v;+1,3)
\qquad\text{to}\qquad
(J_{48};0,3).
\]

The disks used for the blow-ups and blow-downs in Figures~\ref{fig:k13-fr-02}--\ref{fig:k13-fr-09} are disjoint from \(v\).
Thus these operations are realized by moves \textnormal{(O1)}, \textnormal{(O2)}, and \textnormal{(O4)} and their inverses without sliding \(v\) or sliding over \(v\) \cite[Remark~7]{kirby1978calculus}.

By Proposition~\ref{prop:soundness}, the inverse sequence of moves induces an orientation-preserving orbifold diffeomorphism \(F\) from the outgoing orbifold of the last diagram to that of the first diagram.
Since each outgoing orbifold has a unique singular circle of order \(3\), \(F\) sends the surgery-dual knot associated with \(J_{48}\) to that associated with \(m\).
Let \(\Delta_J\) and \(\Delta_m\) be the corresponding singular cocore disks.

Between the two Euler stabilizations, only moves \textnormal{(O1)}, \textnormal{(O2)}, and \textnormal{(O4)} and their inverses are used.
The moves \textnormal{(O1)} and \textnormal{(O4)} are realized by orbifold diffeomorphisms of the traces carrying the singular cocore disks to one another.
The move \textnormal{(O2)} is realized by a connected sum disjoint from these disks.
Thus these moves preserve the longitudes determined by the singular cocore disks.
The first and last moves are a positive Euler stabilization and the inverse of a positive Euler stabilization, respectively.
Hence Lemma~\ref{lem:two-sided-euler-change} gives
\[
k_F(\Delta_J,\Delta_m)=0.
\]
By Definition~\ref{def:relative-euler}, we have
\[
F_*(\lambda_{\Delta_J})=\lambda_{\Delta_m}.
\]

The underlying smooth manifold of the outgoing orbifold of the last diagram is \(S^3_0(J_{48})\).
The surgery-dual knot associated with \(J_{48}\), with the framing determined by \(\Delta_J\), is represented by the zero-framed meridian of \(J_{48}\).
In the first diagram, choose a closed tubular neighborhood \(N(U)\) of \(U\) containing \(m\) in its interior and disjoint from \(K\).
Perform zero surgery on \(U\) inside \(N(U)\) using a smaller tubular neighborhood disjoint from \(m\).
The resulting manifold is a solid torus in which \(m\) is isotopic to the core.
The meridian and preferred longitude of \(m\) in the original diagram correspond to the preferred longitude and meridian of \(U\) on \(\partial N(U)\), respectively, as unoriented slopes.
The manifold obtained by zero surgery on \(m\) is therefore diffeomorphic to \(N(U)\) relative to the boundary.
Under this identification, the surgery-dual knot associated with \(m\), with the framing determined by \(\Delta_m\), is represented by the zero-framed unknot \(U\) in the standard surgery diagram of \(K\).

As in the proof of Corollary~\ref{cor:labeled-pairs}, \(F\) gives an orientation-preserving diffeomorphism
\[
f\colon S^3_0(J_{48})\longrightarrow S^3_0(K)
\]
with the same induced peripheral homomorphism.
The image under \(f\) of the zero-framed meridian of \(J_{48}\) is represented by the zero-framed unknot \(U\) in the standard surgery diagram of \(K\).
Hence \(f\) has property \(U\) in the sense of Manolescu and Piccirillo \cite[Definition~3.12]{manolescupiccirillo2023zero}.
By \cite[Theorem~3.13]{manolescupiccirillo2023zero}, \(f\) extends to a diffeomorphism of the smooth zero-traces.
The trace embedding lemma \cite[Lemma~3.5]{manolescupiccirillo2023zero} implies that \(K\) is smoothly slice if and only if \(J_{48}\) is smoothly slice.

Using KnotJob \cite{schuetz2021fast}, we compute the Bar-Natan cohomology of \(J_{48}\) over \(\mathbb F_3\) from the diagram in Figure~\ref{fig:k13-fr-10}.
The associated graded vector space of the cohomology in homological degree zero with respect to the quantum filtration is one-dimensional in each of quantum degrees \(1\) and \(3\) and vanishes in all other quantum degrees.
Hence \(s_{\mathbb F_3}(J_{48})=2\).
The Rasmussen genus bound \cite[Corollary~2.7]{lipshitzsarkar2014refinement} gives \(g_4(J_{48})\geq1\).
Therefore \(K\) is not smoothly slice.
\end{proof}

Let \(V=S^1\times D^2\) be an oriented solid torus.
Identify \(V\) with a closed tubular neighborhood of an unknot in \(S^3\) by a zero-framed parametrization.
A \textit{pattern} is an oriented knot \(P\subset\Int V\) that is not null-homologous in \(V\).
Choose the orientation of the core of \(V\) so that the winding number of \(P\) is positive.
Let \(\mu_V,\lambda_V\in H_1(\partial V;\Z)\) be the positive meridian and the oriented longitude determined by the product structure of \(V\), respectively.

For an oriented knot \(L\subset S^3\), let \(N(L)\) be a closed tubular neighborhood of \(L\).
Choose an orientation-preserving diffeomorphism from \(V\) to \(N(L)\) whose restriction to the boundary sends \(\lambda_V\) to the oriented preferred longitude of \(L\).
The image of \(P\) under this diffeomorphism is called the \textit{satellite} \(P(L)\).

Let \(N(P)\subset\Int V\) be a closed tubular neighborhood of \(P\).
Let \(\mu_P,\lambda_P\in H_1(\partial N(P);\Z)\) be the positive meridian and the oriented preferred longitude of \(P\subset S^3\), respectively.
A pattern \(P\) is \textit{dualizable} if there are a pattern \(P^*\) in a second solid torus \(V^*\) and an orientation-preserving homeomorphism
\[
h\colon V\setminus\Int N(P)\longrightarrow V^*\setminus\Int N(P^*)
\]
such that
\[
\begin{aligned}
h_*(\mu_V)&=-\mu_{P^*}, & h_*(\lambda_V)&=\lambda_{P^*},\\
h_*(\mu_P)&=-\mu_{V^*}, & h_*(\lambda_P)&=\lambda_{V^*}.
\end{aligned}
\]
We call \(P^*\) the \textit{dual pattern} of \(P\) \cite[Section~3.1]{tagami2022traces}.

\begin{corollary}\label{cor:13n65-infinite-order}
The knot \(13n_{65}\) has infinite order in the smooth knot concordance group.
\end{corollary}

\begin{proof}
Put \(K=13n_{65}\), and let \(U\) and \(f\colon S^3_0(J_{48})\to S^3_0(K)\) be as in the proof of Theorem~\ref{thm:13n65-genus}.
Let \(O\) denote the unknot.
The inverse of \(f\) sends the zero-framed unknot \(U\) to the zero-framed meridian of \(J_{48}\).
Since zero surgery on a knot and its meridian gives \(S^3\), zero surgery on both components of \(K\cup U\) gives \(S^3\).

Let \(V=S^3\setminus\Int N(U)\).
Since \(|\operatorname{lk}(K,U)|=1\), choose an orientation of \(K\) so that the pattern \(P=K\subset\Int V\) has winding number one.
With the zero-framed parametrization of \(V\), we have \(P(O)=K\).
By Remark~3.3 in \cite{tagami2022traces}, the pattern \(P\) is dualizable.
Applying Theorem~6.1 in \cite{tagami2022traces} to the diffeomorphism \(f^{-1}\) between the zero surgeries, we obtain
\[
P^*(O)=J_{48}
\]
up to reversal of knot orientation.

Write \(X_0(L)\) for the smooth zero-trace of a knot \(L\).
Since \(P\) is the dual of \(P^*\), by Corollary~4.4 in \cite{millerpiccirillo2018traces}, we have
\[
X_0(P^*(L))\cong X_0(P(O)\# L)=X_0(K\# L)
\]
for every knot \(L\).

Let \(\mathcal C\) be the smooth knot concordance group.
A \textit{right-handed null-homologous twist} on a knot \(J\) is the operation induced by \((-1)\)-surgery along an unknot \(\alpha\subset S^3\setminus J\) with \(\operatorname{lk}(\alpha,J)=0\).
Following Definition~7 in \cite{donatone2026conway}, write \([J_0]\preceq[J_1]\) if \(J_0\) is obtained from \(J_1\) by a finite sequence of concordances and right-handed null-homologous twists.
Put
\[
\mathcal C_+=\{[J]\in\mathcal C\mid [O]\preceq[J]\}
\qquad\text{and}\qquad
\mathcal C_-=\{[J]\in\mathcal C\mid [J]\preceq[O]\}.
\]
A positive-to-negative crossing change is a right-handed null-homologous twist.
Since the unknotting number of \(K\) is one \cite{knotinfo}, either \(O\) is obtained from \(K\) or \(K\) is obtained from \(O\) by such a crossing change.
Thus \([K]\in\mathcal C_+\cup\mathcal C_-\).

By Section~2 in \cite{donatone2026conway}, the Rasmussen invariant \(s_{\mathbb F_3}\) is a concordance invariant that is monotone with respect to \(\preceq\).
By the computation in the proof of Theorem~\ref{thm:13n65-genus}, we have
\[
s_{\mathbb F_3}(P^*(O))=s_{\mathbb F_3}(J_{48})=2.
\]
Applying Proposition~15 in \cite{donatone2026conway} to \(P^*\), we conclude that \(K\) has infinite order in the smooth knot concordance group.
\end{proof}

\begin{remark}
Kirby calculus has been used to obstruct smooth sliceness by constructing pairs of knots with diffeomorphic zero-traces \cite{piccirillo2020conway}.
Manolescu and Piccirillo verify property \(U\) by following the image of a framed meridian \cite[Remark~6.6]{manolescupiccirillo2023zero}.

In the ordinary Kirby calculus, a handle slide over a component need not preserve the corresponding surgery-dual knot with its framing.
The restriction in \textnormal{(O4)} ensures that the singular cocore disks are preserved.
Euler stabilization transfers a nontrivial label to a meridian of the original component, allowing subsequent handle slides over the original component.
The moves \textnormal{(O1)}, \textnormal{(O2)}, and \textnormal{(O4)} preserve the longitudes determined by the singular cocore disks.
The change under Euler stabilization is given by Proposition~\ref{prop:euler-slope}.
Thus the change of longitude along a sequence of orbifold Kirby moves is determined by the signs and directions of the Euler stabilizations on the corresponding components.

In the proof of Theorem~\ref{thm:13n65-genus}, the correspondence between the surgery-dual knots follows from their labels.
The contributions of the two Euler stabilizations cancel, so the framing required for property \(U\) is preserved without computing the peripheral homomorphism for each move.
\end{remark}


\clearpage
\appendix
\section{The labeled framed diagrams for \texorpdfstring{\(13n_{65}\)}{13n65}}
\label{app:application-diagrams}

\begin{figure}[!ht]
\centering
\makebox[\linewidth][c]{\includegraphics[width=\dimexpr\paperwidth-119pt\relax]{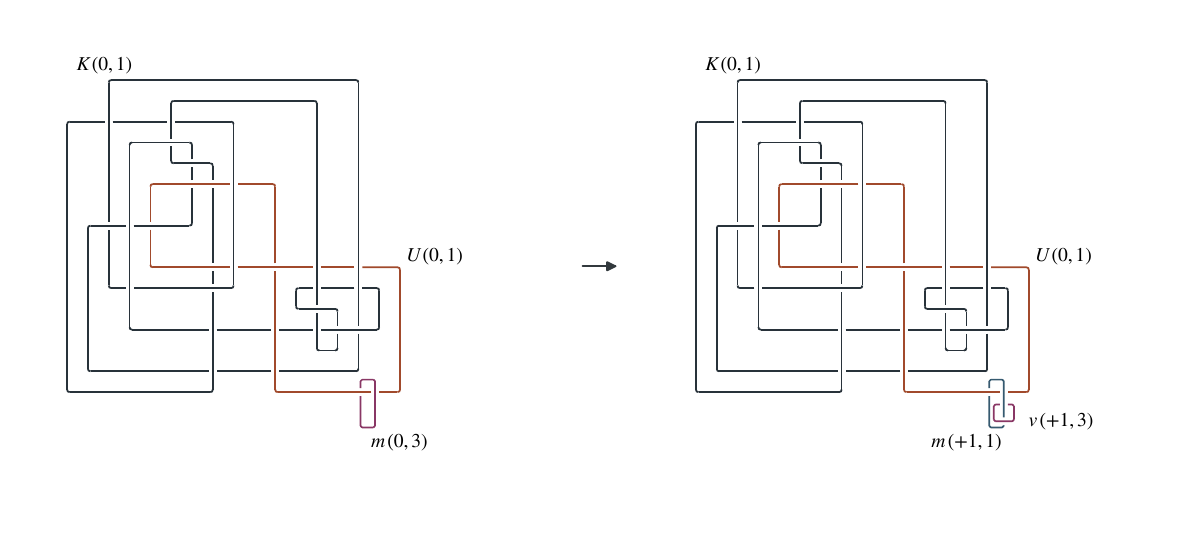}}
\caption{Positive Euler stabilization on \(m\).}
\label{fig:k13-fr-01}
\par\vspace{2\baselineskip}
\makebox[\linewidth][c]{\includegraphics[width=\dimexpr\paperwidth-119pt\relax]{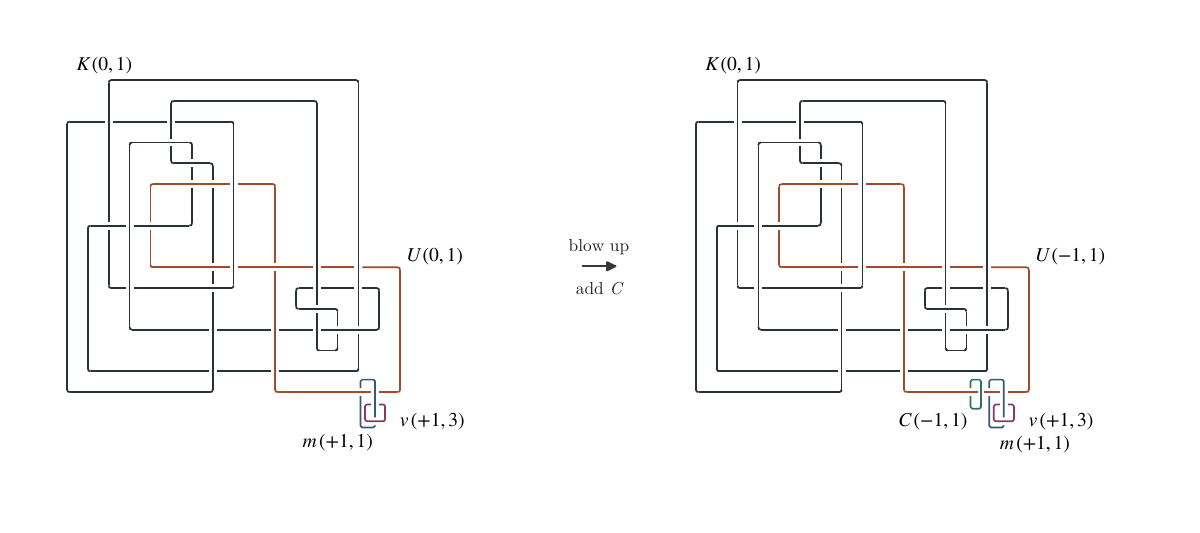}}
\caption{Negative meridional blow-up on \(U\), introducing \(C\).}
\label{fig:k13-fr-02}
\end{figure}
\clearpage

\begin{figure}[!ht]
\centering
\makebox[\linewidth][c]{\includegraphics[width=\dimexpr\paperwidth-54pt\relax]{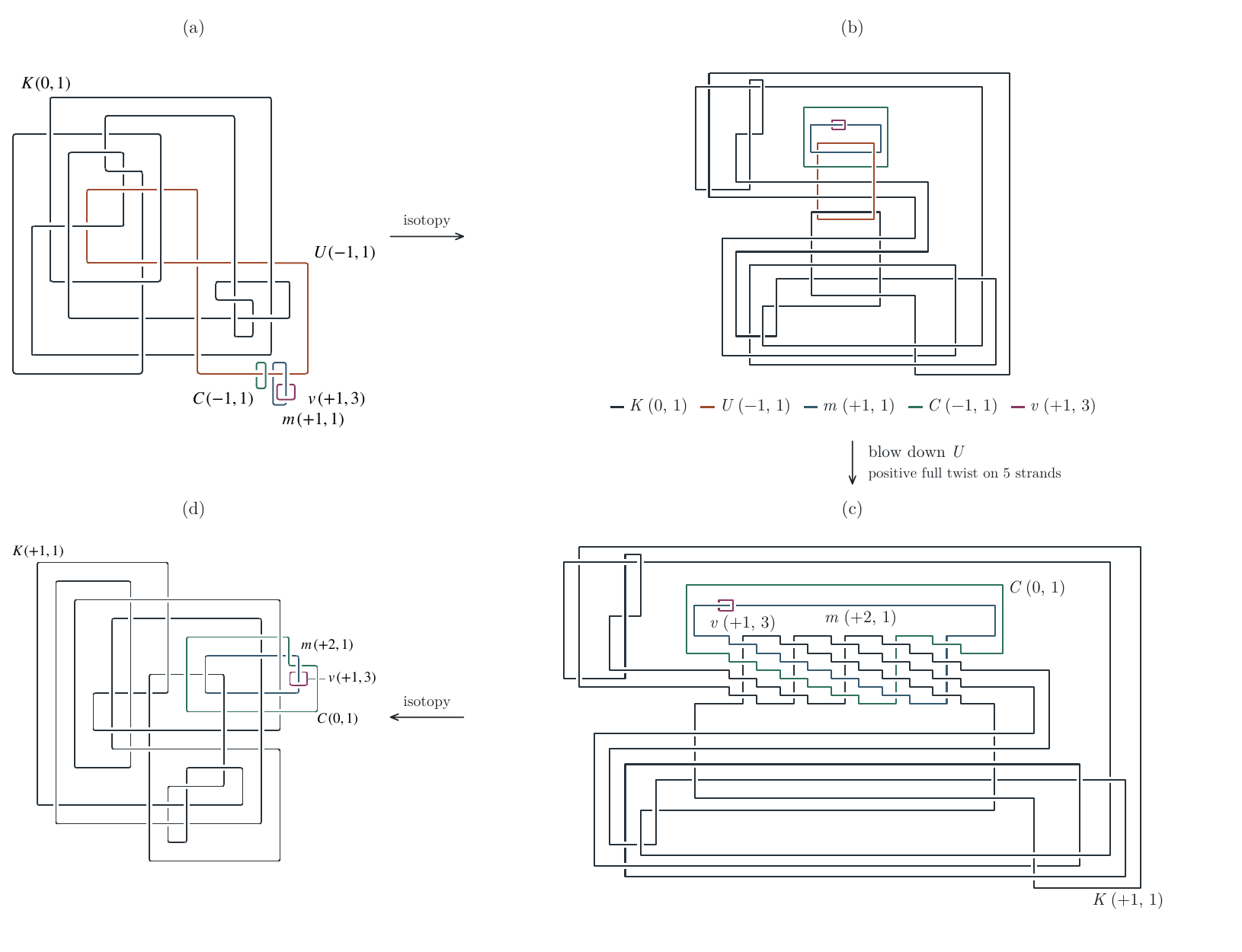}}
\caption{Blow down the \((-1)\)-framed component \(U\) from (b) to (c).}
\label{fig:k13-fr-03}
\end{figure}
\clearpage

\begin{figure}[!ht]
\centering
\makebox[\linewidth][c]{\includegraphics[width=\dimexpr\paperwidth-54pt\relax]{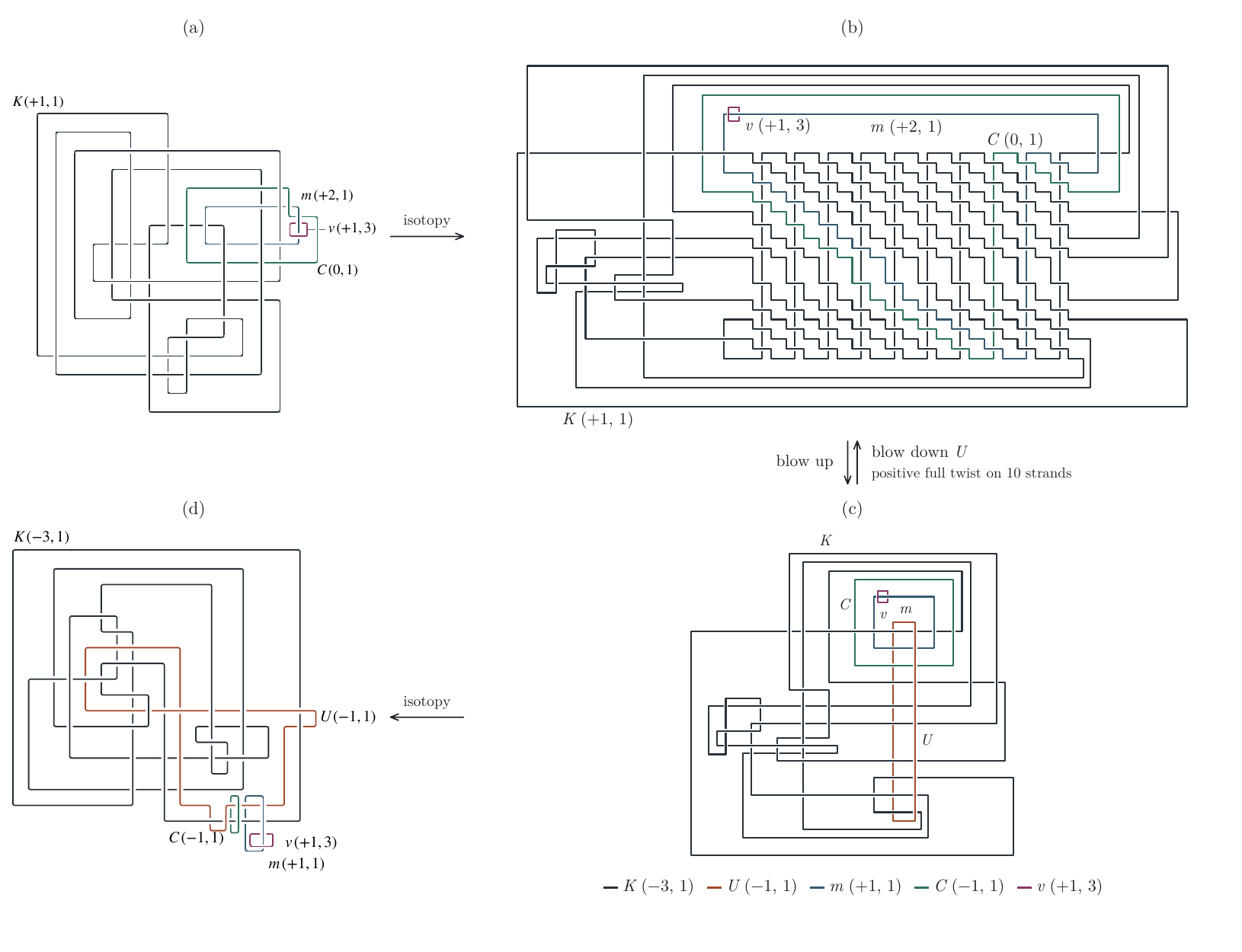}}
\caption{Blow up from (b) to (c), introducing the \((-1)\)-framed component \(U\).}
\label{fig:k13-fr-04}
\end{figure}
\clearpage

\begin{figure}[!ht]
\centering
\makebox[\linewidth][c]{\includegraphics[width=\dimexpr\paperwidth-119pt\relax]{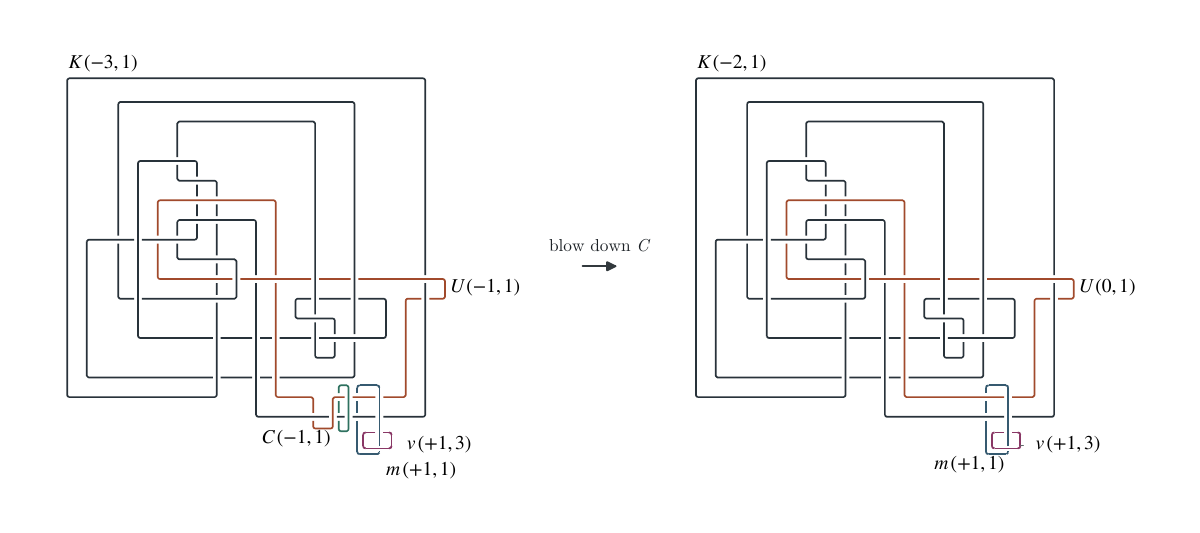}}
\caption{Blow down \(C\), changing the framing \(0\) on \(U\).}
\label{fig:k13-fr-05}
\par\vspace{2\baselineskip}
\makebox[\linewidth][c]{\includegraphics[width=\dimexpr\paperwidth-119pt\relax]{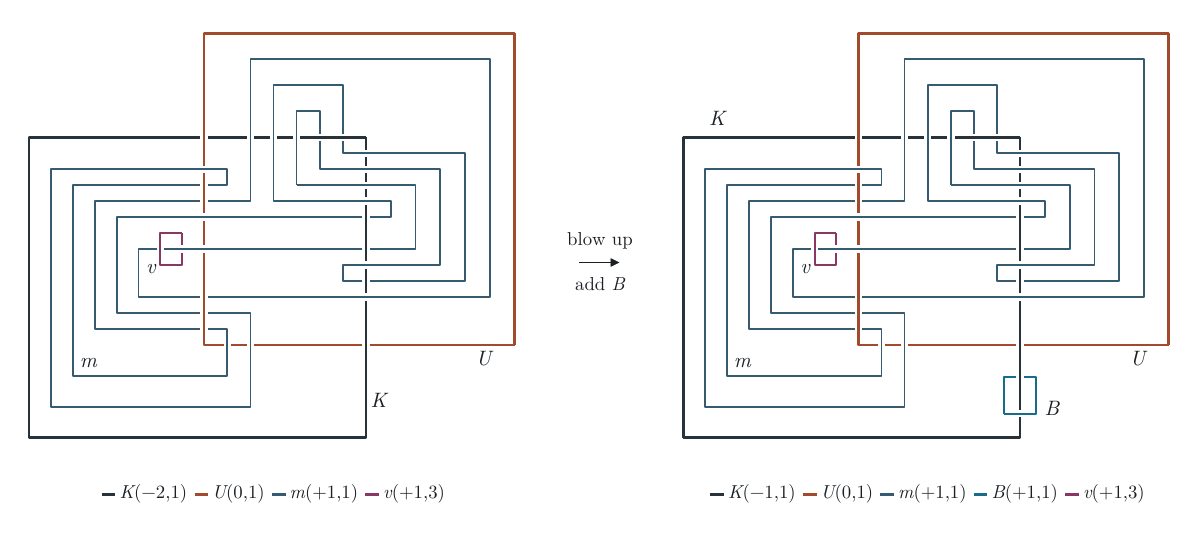}}
\caption{Positive meridional blow-up on \(K\), introducing \(B\).}
\label{fig:k13-fr-06}
\end{figure}
\clearpage

\begin{figure}[!ht]
\centering
\makebox[\linewidth][c]{\includegraphics[width=\dimexpr\paperwidth-54pt\relax]{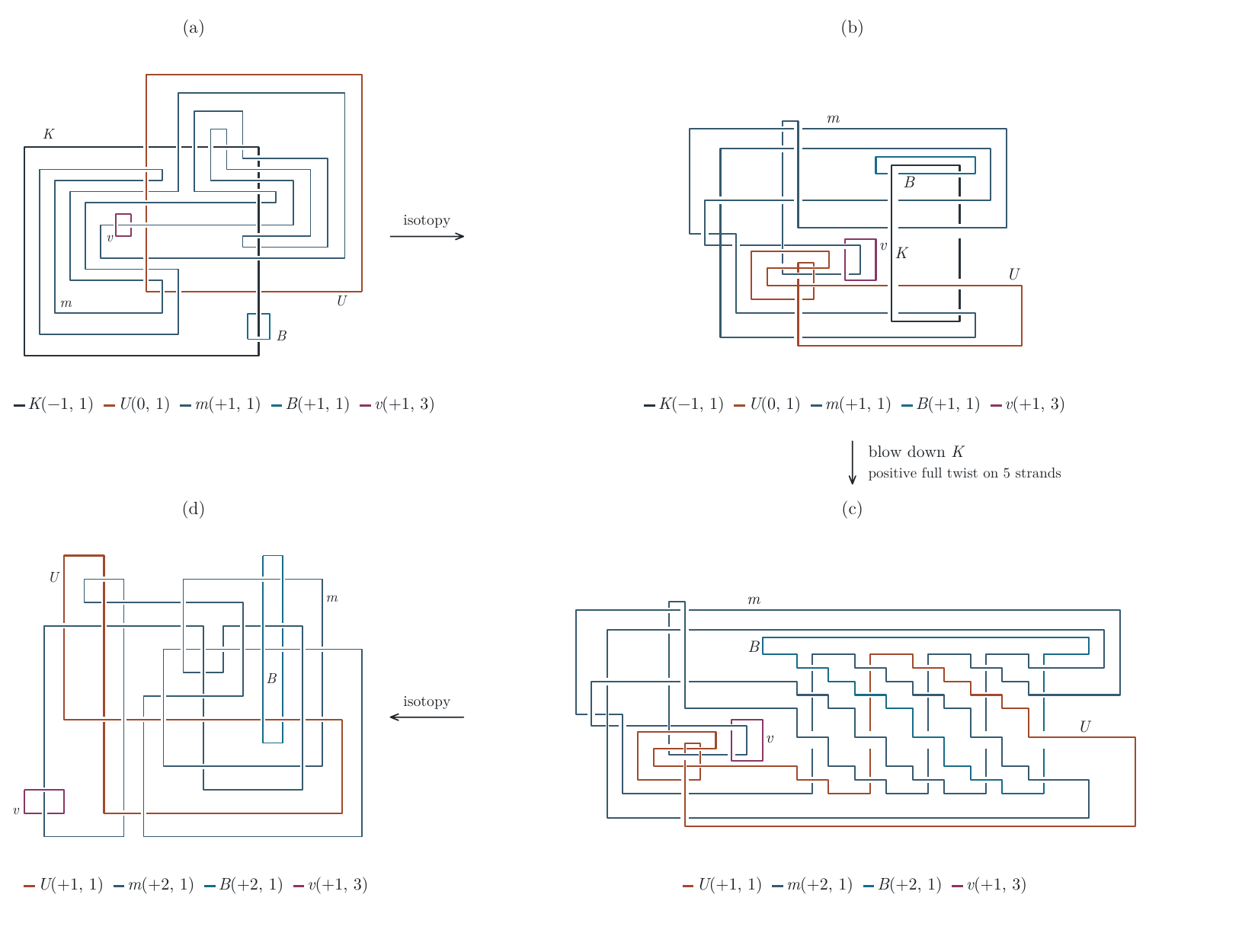}}
\caption{Blow down the \((-1)\)-framed component \(K\) from (b) to (c).}
\label{fig:k13-fr-07}
\end{figure}
\clearpage

\begin{figure}[!ht]
\centering
\makebox[\linewidth][c]{\includegraphics[width=\dimexpr\paperwidth-54pt\relax]{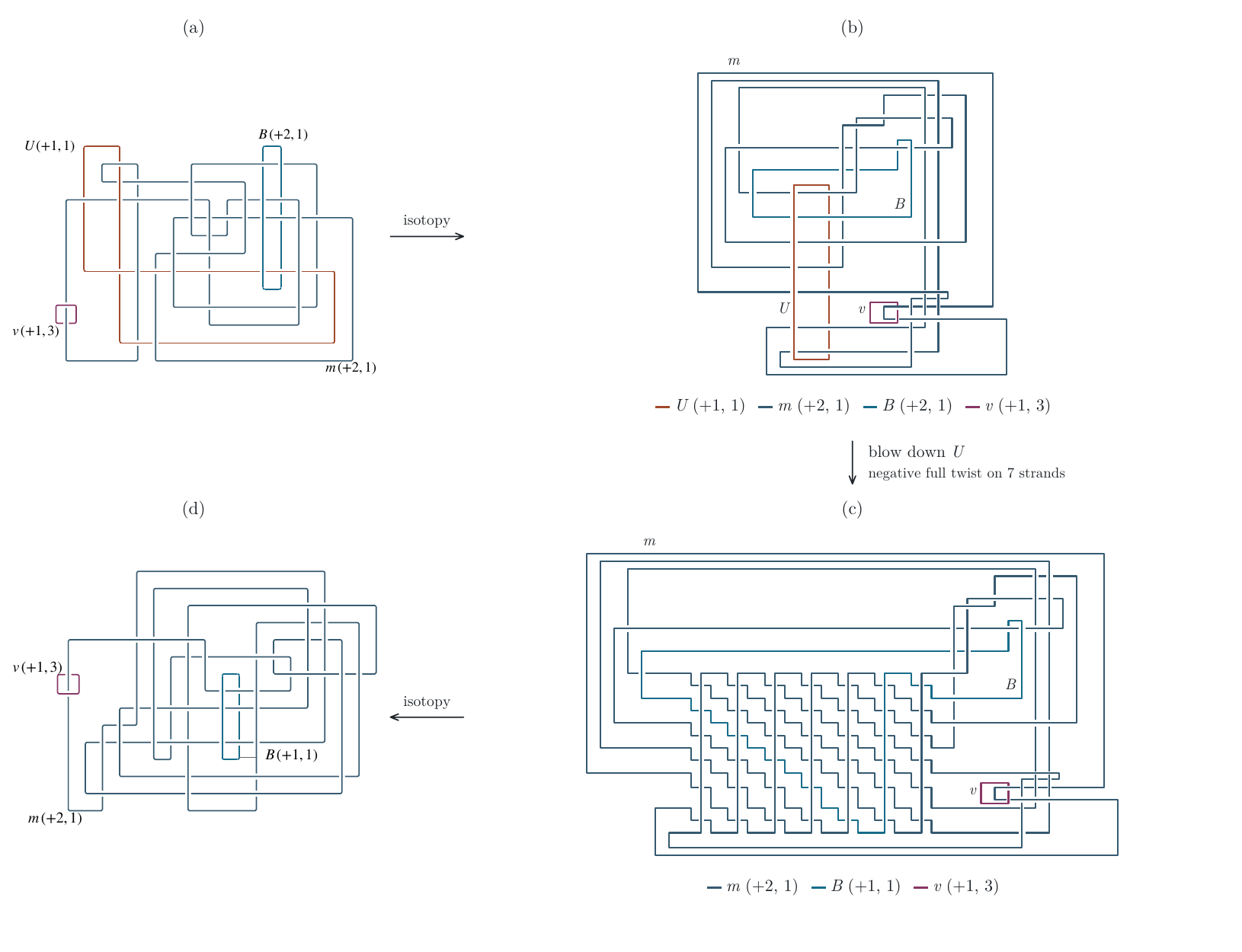}}
\caption{Blow down the \((+1)\)-framed component \(U\) from (b) to (c).}
\label{fig:k13-fr-08}
\end{figure}
\clearpage

\begin{figure}[!ht]
\centering
\makebox[\linewidth][c]{\includegraphics[width=\dimexpr\paperwidth-119pt\relax]{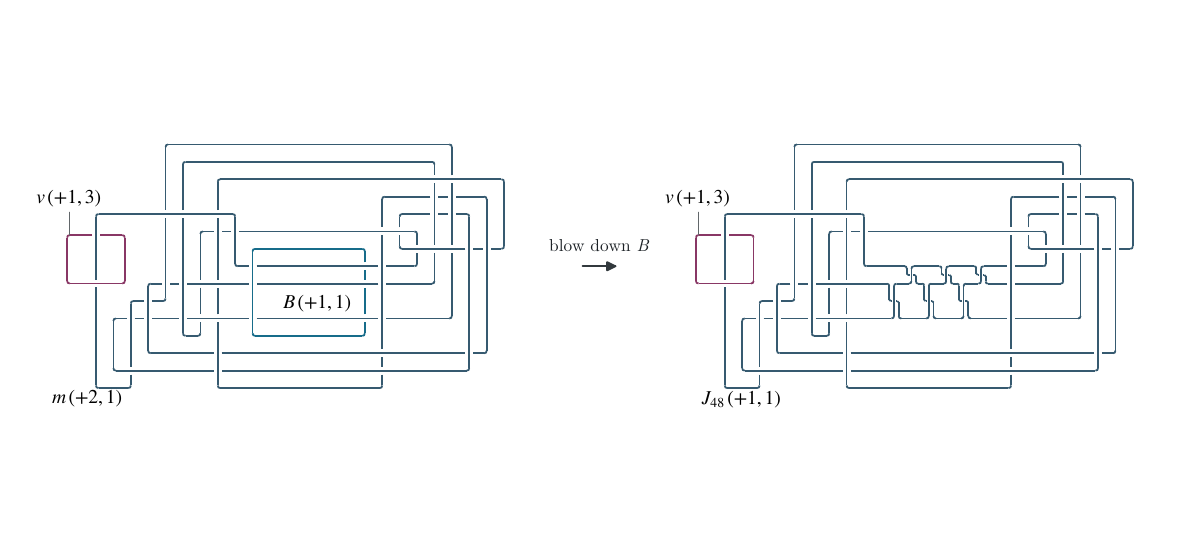}}
\caption{Blow down \(B\), giving a negative full twist on the three strands of \(m\).}
\label{fig:k13-fr-09}
\par\vspace{2\baselineskip}
\makebox[\linewidth][c]{\includegraphics[width=\dimexpr\paperwidth-119pt\relax]{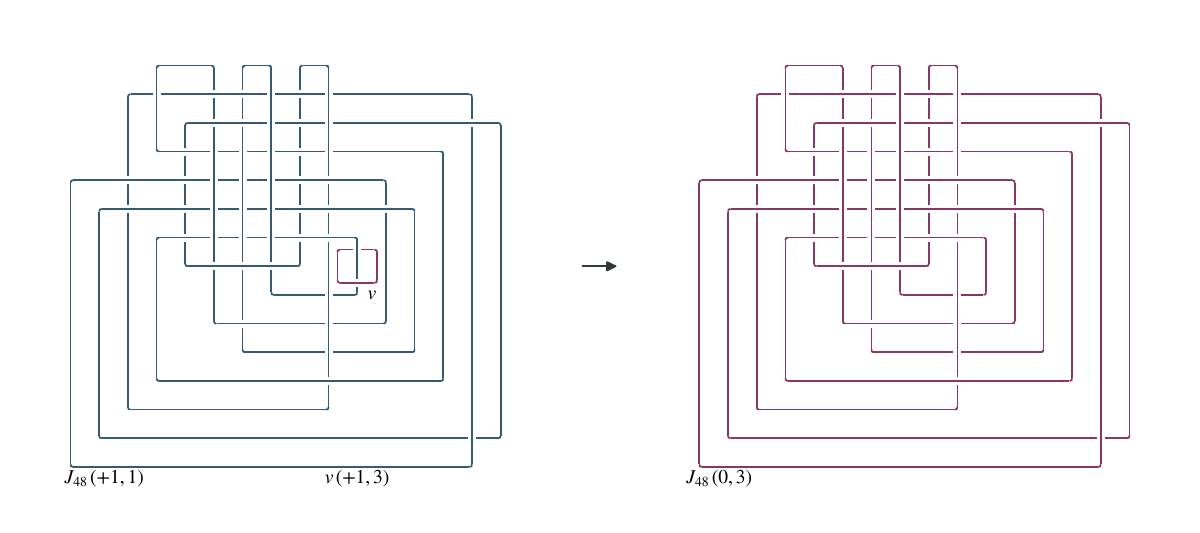}}
\caption{Inverse of a positive Euler stabilization \(v\).}
\label{fig:k13-fr-10}
\end{figure}
\clearpage

\section*{Declaration of AI use}

The author introduced the labeled framed links used in this paper, devised Euler stabilization, and provided the initial ideas for the proof of completeness.
ChatGPT (OpenAI), using GPT-5.6 Sol, completed the proof of completeness based on these ideas and identified the work of Habiro and Widmer used in the proof.
GPT-6.2 Astra was used to find the application of the calculus to the smooth sliceness of \(13n_{65}\), including the sequence of moves in Section~\ref{sec:application}.
ChatGPT was also used extensively in drafting and revising the manuscript.
The author verified all proofs and computations and takes full responsibility for the contents of this paper.


\begin{thebibliography}{99}

\bibitem{choi-lee-handles-I}
S.~Choi and J.~Lee,
\emph{Orbifold Morse Handles I. Morse Indices and Isomorphism Classes of Ordered Handles},
\href{https://arxiv.org/abs/2611.21153v1}{arXiv:2611.21153v1}, 2026.

\bibitem{choi-lee-handles-II}
S.~Choi and J.~Lee,
\emph{Orbifold Morse Handles II. Boundary Regions, Gluing Maps, and Surgery Cobordisms},
\href{https://arxiv.org/abs/2611.22293v1}{arXiv:2611.22293v1}, 2026.

\bibitem{donatone2026conway}
C.~Donatone, M.~Kegel, L.~Lewark, and P.~Tru\"ol,
\emph{The Conway knot has infinite concordance order},
\href{https://arxiv.org/abs/2606.30422v2}{arXiv:2606.30422v2}, 2026.

\bibitem{gompfstipsicz1999}
R.~E.~Gompf and A.~I.~Stipsicz,
\emph{4-Manifolds and Kirby Calculus},
Graduate Studies in Mathematics, vol.~20,
American Mathematical Society, Providence, RI, 1999.
\href{https://doi.org/10.1090/gsm/020}{doi:10.1090/gsm/020}.

\bibitem{grlj2026khovanov}
J.~Grlj,
\emph{Khovanov homology obstructs smooth sliceness of the Conway knot},
\href{https://arxiv.org/abs/2612.13936v1}{arXiv:2612.13936v1}, 2026.

\bibitem{habirowidmer2014kirby}
K.~Habiro and T.~Widmer,
\emph{On Kirby calculus for null-homotopic framed links in \(3\)-manifolds},
Algebr. Geom. Topol. \textbf{14} (2014), 115--134.
\href{https://doi.org/10.2140/agt.2014.14.115}{doi:10.2140/agt.2014.14.115}.

\bibitem{kankaanrinta2007equivariant}
M.~Kankaanrinta,
\emph{Equivariant collaring, tubular neighbourhood and gluing theorems for proper Lie group actions},
Algebr. Geom. Topol. \textbf{7} (2007), 1--27.
\href{https://doi.org/10.2140/agt.2007.7.1}{doi:10.2140/agt.2007.7.1}.

\bibitem{kirby1978calculus}
R.~Kirby,
\emph{A calculus for framed links in \(S^3\)},
Invent. Math. \textbf{45} (1978), 35--56.
\href{https://doi.org/10.1007/BF01406222}{doi:10.1007/BF01406222}.

\bibitem{kronheimermrowka1995surfaces}
P.~B.~Kronheimer and T.~S.~Mrowka,
\emph{Gauge theory for embedded surfaces, II},
Topology \textbf{34} (1995), 37--97.
\href{https://doi.org/10.1016/0040-9383(94)E0003-3}{doi:10.1016/0040-9383(94)E0003-3}.

\bibitem{lambropoulourourke1997markov}
S.~Lambropoulou and C.~P.~Rourke,
\emph{Markov's theorem in \(3\)-manifolds},
Topology Appl. \textbf{78} (1997), no.~1--2, 95--122.
\href{https://doi.org/10.1016/S0166-8641(96)00151-4}{doi:10.1016/S0166-8641(96)00151-4}.

\bibitem{lickorish1962representation}
W.~B.~R.~Lickorish,
\emph{A representation of orientable combinatorial \(3\)-manifolds},
Ann. of Math. (2) \textbf{76} (1962), 531--540.

\bibitem{lipshitzsarkar2014refinement}
R.~Lipshitz and S.~Sarkar,
\emph{A refinement of Rasmussen's \(s\)-invariant},
Duke Math. J. \textbf{163} (2014), 923--952.
\href{https://doi.org/10.1215/00127094-2644466}{doi:10.1215/00127094-2644466}.

\bibitem{knotinfo}
C.~Livingston and A.~H.~Moore,
\emph{KnotInfo: Table of Knot Invariants},
\url{https://knotinfo.org/}, accessed December~10, 2026.

\bibitem{manolescu2026knots}
C.~Manolescu,
\emph{From knots to four-manifolds},
Proceedings of the International Congress of Mathematicians 2026, vol.~2,
Society for Industrial and Applied Mathematics, Philadelphia, 2026.
\href{https://doi.org/10.1137/25M1806703}{doi:10.1137/25M1806703}.

\bibitem{manolescupiccirillo2023zero}
C.~Manolescu and L.~Piccirillo,
\emph{From zero surgeries to candidates for exotic definite four-manifolds},
J. Lond. Math. Soc. (2) \textbf{108} (2023), 2001--2036.
\href{https://doi.org/10.1112/jlms.12800}{doi:10.1112/jlms.12800}.

\bibitem{millerpiccirillo2018traces}
A.~N.~Miller and L.~Piccirillo,
\emph{Knot traces and concordance},
J. Topol. \textbf{11} (2018), no.~1, 201--220.
\href{https://doi.org/10.1112/topo.12054}{doi:10.1112/topo.12054}.
\href{https://arxiv.org/abs/1702.03974v3}{arXiv:1702.03974v3}.

\bibitem{piccirillo2020conway}
L.~Piccirillo,
\emph{The Conway knot is not slice},
Ann. of Math. (2) \textbf{191} (2020), 581--591.
\href{https://doi.org/10.4007/annals.2020.191.2.5}{doi:10.4007/annals.2020.191.2.5}.

\bibitem{schuetz2021fast}
D.~Sch\"utz,
\emph{A fast algorithm for calculating \(s\)-invariants},
Glasg. Math. J. \textbf{63} (2021), 378--399.
\href{https://doi.org/10.1017/S0017089520000257}{doi:10.1017/S0017089520000257}.

\bibitem{tagami2022traces}
K.~Tagami,
\emph{Notes on constructions of knots with the same trace},
Hiroshima Math. J. \textbf{52} (2022), no.~1, 1--15.
\href{https://doi.org/10.32917/h2021005}{doi:10.32917/h2021005}.

\bibitem{turaev2010quantum}
V.~G.~Turaev,
\emph{Quantum Invariants of Knots and 3-Manifolds},
2nd revised ed., De Gruyter, 2010.

\bibitem{wallace1960modifications}
A.~H.~Wallace,
\emph{Modifications and cobounding manifolds},
Canad. J. Math. \textbf{12} (1960), 503--528.

\end{thebibliography}
\end{document}